\documentclass[11pt,letterpaper,twoside,leqno]{article}

\usepackage[T1]{fontenc}
\usepackage{lmodern}
\usepackage{amsmath,amssymb,amsthm,aliascnt}
\usepackage[textwidth=488pt,textheight=606pt,centering,headheight=14pt,
        headsep=12pt,footskip=24pt]{geometry}
\usepackage{microtype}
\usepackage{titlesec,fancyhdr}
\usepackage[hidelinks]{hyperref}
\usepackage[nameinlink,noabbrev]{cleveref}

\hypersetup{
pdftitle={Small-time global exact controllability to trajectories for the one-dimensional cubic heat equation},
pdfauthor={},pdfsubject={Dirichlet boundary control at one end of an interval},
pdfkeywords={semilinear heat equation, exact controllability to trajectories, nodal intervals},
pdfcreator={LaTeX},pdfcreationdate={},pdfmoddate={}
}
\ifdefined\pdfinfoomitdate\pdfinfoomitdate=1\fi
\ifdefined\pdftrailerid\pdftrailerid{}\fi
\ifdefined\pdfvariable
\pdfvariable suppressoptionalinfo 767\relax
\fi

\allowdisplaybreaks[2]
\numberwithin{equation}{section}
\newcommand{\sectiontitle}[1]{#1.}
\titleformat{\section}{\normalfont\bfseries}{\thesection.}{.5em}{\sectiontitle}
\titleformat{\subsection}[runin]{\normalfont\bfseries}{\thesubsection.}{.5em}{}[.]
\titleformat{name=\section,numberless}[block]{\centering\normalfont\footnotesize}{}{0pt}{}
\titlespacing{\section}{\parindent}{10pt plus 3pt minus 2pt}{5pt plus 1pt}
\titlespacing{\subsection}{\parindent}{7pt plus 2pt minus 1pt}{.5em}

\newtheoremstyle{result}{3pt plus 1pt}{3pt plus 1pt}{\itshape}
{\parindent}{\normalfont\scshape}{.}{.55em}{}
\newtheoremstyle{comment}{3pt plus 1pt}{3pt plus 1pt}{}
{\parindent}{\normalfont\itshape}{.}{.55em}{}
\theoremstyle{result}
\newtheorem{theorem}{Theorem}[section]
\newaliascnt{definition}{theorem}
\newtheorem{definition}[definition]{Definition}
\aliascntresetthe{definition}
\newaliascnt{proposition}{theorem}
\newtheorem{proposition}[proposition]{Proposition}
\aliascntresetthe{proposition}
\newaliascnt{lemma}{theorem}
\newtheorem{lemma}[lemma]{Lemma}
\aliascntresetthe{lemma}
\theoremstyle{comment}
\newaliascnt{remark}{theorem}
\newtheorem{remark}[remark]{Remark}
\aliascntresetthe{remark}
\crefname{theorem}{Theorem}{Theorems}
\crefname{lemma}{Lemma}{Lemmas}
\crefname{proposition}{Proposition}{Propositions}
\crefname{definition}{Definition}{Definitions}
\crefname{remark}{Remark}{Remarks}
\crefname{section}{section}{sections}
\crefname{equation}{}{}
\renewenvironment{proof}[1][\proofname]
{\par\pushQED{\qed}\normalfont\smallskip\indent\textit{#1.}\enspace\ignorespaces}
{\popQED\par\smallskip}
\newcommand{\R}{\mathbb R}
\newcommand{\E}{\mathcal E}
\newcommand{\norm}[1]{\lVert#1\rVert}
\newcommand{\dd}{\,d}
\newcommand{\step}[1]{\par\emph{#1 step.}\enspace\ignorespaces}

\begin{document}

\title{\bf Small-time global exact controllability to trajectories for the one-dimensional cubic heat equation}

\author{Qi L\"u\thanks{School of Mathematics, Sichuan University, Chengdu 610064, China. E-mail: \texttt{lu@scu.edu.cn}. Qi L\"u is supported by the National Natural Science Foundation of China under grant 12025105.}
	\and	Yu Wang\thanks{School of Mathematics, Southwest Jiaotong University, Chengdu 611756, China. E-mail: \texttt{yuwangmath@163.com}. Yu Wang is supported by the National Natural Science Foundation of China under grant 12401589 and by Sichuan Science and Technology Program under grant 2026NSFSC0777.}}
\date{}
\maketitle

\begin{abstract}
	We consider the one-dimensional heat equation with a cubic source term
	and a Dirichlet control at one end of the interval. We prove that, for
	every prescribed positive time, any bounded initial state can be steered
	to the final state of any bounded solution of the same system by means
	of a bounded control; taking the reference solution to be zero gives
	small-time global null controllability. The main difficulty is to avoid
	blow-up for large initial data. We extend the initial state to a larger
	interval so as to prescribe, at a given time, the points at which the
	solution coincides with a second solution. A comparison argument then
	reduces the problem to estimating the derivative at the uncontrolled
	end. We count the oscillations of the difference between the two
	solutions and show that the suitably normalized amplitude of the
	original solution satisfies a linear heat equation in the limit. This
	answers Open Problems~1 and~2 raised in \cite{Coron2007}.
\end{abstract}


\section{Introduction}\label{sec:intro}

\subsection{Statement of the main result}
Let $L>0$. We are concerned with the boundary control system
\begin{equation}
\label{system}
\begin{cases}
\displaystyle y_t
   = y_{xx}+f(y), & 0<x<L,\\[4pt]
y(t,0)=0,\quad y(t,L)=u(t),\\[4pt]
y(0,x)=y_0(x), & x\in(0,L),
\end{cases}
\end{equation}
where the state at time $t$ is $y(t,\cdot)$ and the control is $u(t)\in\R$. All the data and solutions of this control system are real-valued.
We take
\begin{equation}
\label{cubic}
f(y)=y^3.
\end{equation}
Let $T>0$ and let $\widehat y$ be a bounded solution of
\cref{system,cubic} on $[0,T]$ for some bounded initial state
$\widehat y_0$ and some bounded control $\widehat u$.
Coron \cite[Open Problems~1 and~2, p.~218]{Coron2007} asked whether
a boundary control can prevent blow-up up to any prescribed time $T$
and, more precisely, whether one can also prescribe the final state
as follows. Given an initial
state $y_0\in L^\infty(0,L)$, can one choose $u\in L^\infty(0,T)$ so
that the solution starting from $y_0$ is defined up to time $T$ and
satisfies
\begin{align}
\label{target}
y(T,\cdot)=\widehat y(T,\cdot)\,?
\end{align}

Let us first see why blow-up is an obstruction if the sign of the
control is prescribed. Let $e_1$ be the positive
first eigenfunction of $-d^2/dx^2$ with homogeneous Dirichlet boundary
conditions, normalized by $\int_0^Le_1\dd x=1$. If $y_0\geq0$ and
$u\geq0$, the maximum principle gives $y\geq0$ as long as the solution
exists. For $m(t)=\int_0^L y(t,x)e_1(x)\dd x$, integration by
parts and Jensen's inequality give
\begin{align*}
m'(t)=-\frac{\pi^2}{L^2}m(t)-e_1'(L)u(t)+\int_0^L y^3e_1\dd x
\geq -\frac{\pi^2}{L^2}m(t)+m(t)^3 .
\end{align*}
If $m(0)>\pi/L$, comparison with the scalar differential equation
$z'=z^3-(\pi/L)^2z$, $z(0)=m(0)$, gives a finite upper bound on
the time of existence independent of the nonnegative control.
We allow $u$ to take both signs.

Let us specify the notion of solution for bounded initial data.
We denote by $S_L(t)$ the Dirichlet heat semigroup on $(0,L)$, by
$G_L(t,x,\xi)$ its kernel, and by
$P_L(t,x)=-\partial_\xi G_L(t,x,L)$ the kernel associated with the control.
\begin{definition}\label{solution}
Let $y_0\in L^\infty(0,L)$ and $u\in L^\infty(0,T)$. A bounded mild
solution of \cref{system,cubic} on $[0,T]$ with initial condition $y_0$
is a function
$
y\in C([0,T];L^2(0,L))\cap L^\infty((0,T)\times(0,L))
$
such that, for every $t\in[0,T]$, we have in $L^2(0,L)$
\begin{align}
\label{mild}
y(t)=S_L(t)y_0+\int_0^t P_L(t-s,\cdot)u(s)\dd s
                  +\int_0^t S_L(t-s)y(s)^3\dd s .
\end{align}
\end{definition}

Here and below $y(t)$ stands for $y(t,\cdot)$. We impose no
compatibility condition at the corners $(0,0)$ and $(0,L)$.
The main result of this paper gives an affirmative answer to the
above question in arbitrarily small time.

\begin{theorem}\label{main}
Let $L>0$, $T>0$, $\widehat y_0\in L^\infty(0,L)$ and
$\widehat u\in L^\infty(0,T)$. Assume that the system \cref{system} with \cref{cubic} has a
bounded mild solution $\widehat y$ on $[0,T]$ for the initial state
$\widehat y_0$ and the control $\widehat u$. Then, for every
$y_0\in L^\infty(0,L)$, there exists a control $u\in L^\infty(0,T)$
such that the Cauchy--Dirichlet problem \cref{system} with
\cref{cubic} has a bounded mild solution $y$ on $[0,T]$ satisfying
\begin{align*}
y(0,\cdot)=y_0,\qquad y(T,\cdot)=\widehat y(T,\cdot).
\end{align*}
\end{theorem}

Applying \cref{main} on $[0,T']$, with $0<T'<T$, and taking
$u=\widehat u$ afterwards, we get $y(t)=\widehat y(t)$ for every
$t\in[T',T]$. In particular, taking $\widehat y=0$ gives small-time
global null controllability.

\begin{remark}
For given $y_0$ and $u$ there is at most one solution in the sense of
\cref{solution}. Indeed, on the range of two bounded solutions the
function $f$ is Lipschitz continuous, and one applies Gronwall's
inequality to their difference in $L^2(0,L)$. The bounds on the solution
and on the control in \cref{main} may depend on $y_0$, $L$, $T$,
and the reference trajectory and its control.
\end{remark}

\begin{remark}
In the notation of Coron and Tr\'elat \cite{CoronTrelat2004}, a
\emph{steady-state} of \cref{system,cubic} is a function
$\bar y\in C^2([0,L])$ satisfying
\begin{align}
\label{stationary}
\bar y_{xx}+\bar y^3=0,\qquad \bar y(0)=0 .
\end{align}
The corresponding control is $\bar u=\bar y(L)$. Let $\mathcal S$ be
the set of steady-states endowed with the $C^2$ topology. The first
integral
\begin{align}
\label{firstintegral}
\bar y_x(x)^2+\tfrac12\bar y(x)^4=\bar y_x(0)^2
\end{align}
shows that the solution $y^\alpha$ of \cref{stationary} with
$y^\alpha_x(0)=\alpha$ is defined on $[0,L]$ for every $\alpha\in\R$.
Hence $\mathcal S$ is connected, since $\alpha\mapsto y^\alpha$ is
continuous and onto. By \cite[Theorem~1.2]{CoronTrelat2004}, one may
therefore steer any one of these steady-states to any other in some
time $T>0$. Taking $\widehat y(t,x)=\bar y(x)$ in \cref{main}, we
see that one can steer any initial state in $L^\infty(0,L)$ to any
one of these steady-states in any prescribed time $T>0$.
\end{remark}

\subsection{Related work in literature}
For the linear heat equation, steering a solution to a trajectory
amounts to driving the difference of two solutions to zero.
Fattorini and Russell \cite[Theorem~3.3]{Fattorini1971} proved by the
moment method that one boundary control suffices to drive every
$L^2$ initial state on an interval to zero in any positive time.
The restriction on the target in \cref{target} is essential even in
this linear setting. On $(0,1)$, with the left endpoint held at zero,
Martin, Rosier, and Rouchon \cite[Theorem~1.1]{Martin2016} showed
that every state reachable from zero extends to an odd holomorphic
function on $\{x+iy:|x|+|y|<1\}$. For controls applied at
both endpoints of an interval, Dard\'e and Ervedoza \cite{Darde2018}
gave a sufficient condition for reachability in terms of holomorphic
extension to a slightly larger square. For a survey of the
characterization of reachable states of the heat equation in terms
of Hilbert spaces of holomorphic functions, see Tucsnak
\cite{TucsnakICM}.

In several space dimensions, the two main approaches to null
controllability of the heat equation are the spectral method of Lebeau
and Robbiano \cite{Lebeau1995,LeRousseau2022} and the global Carleman
estimates of Fursikov and Imanuvilov \cite{FursikovImanuvilov96}.

For semilinear equations, the difference $z=y-\widehat y$ satisfies
$z_t-z_{xx}=f(\widehat y+z)-f(\widehat y)$. When $f$ is globally
Lipschitz continuous, the quotient of the right-hand side by $z$
is uniformly bounded wherever $z\ne0$. In this case Fabre, Puel,
and Zuazua \cite{Fabre1995} proved approximate controllability
with either interior or boundary controls. For exact controllability
to trajectories, Fursikov and Imanuvilov
\cite[Chapter~I, Theorems~4.2 and~4.3]{FursikovImanuvilov96} obtained
local results for $C^1$ nonlinearities under regularity assumptions
on the reference solution and a smallness condition on the initial
perturbation in $W^{1,\infty}$. Near zero, Liu and Zhang
\cite[Theorem~1.1]{Liu2026a} quantified how closely the controlled
solutions of a semilinear parabolic equation and its linearization
can track each other while both reach zero at time $T$.

For nonlinearities of superlinear growth, Fern\'andez-Cara
\cite[Theorems~2.1 and~2.2]{FernandezCara1997} proved null
controllability with interior or boundary controls for continuous
initial data when $f$ is locally Lipschitz continuous, $f(0)=0$,
and $f(s)=o(|s|\log|s|)$ at infinity. For distributed controls,
Fern\'andez-Cara and Zuazua
\cite[Theorem~1.2]{FernandezCara2000a} assumed
$f(s)=o(|s|\log^{3/2}|s|)$, a growth condition compatible with
finite-time blow-up of the free solution. Their notion of null
controllability in \cite[(1.6)]{FernandezCara2000a} also includes
steering the solution to the final state of any given bounded
trajectory. Ervedoza, Lemoine, and M\"unch \cite{Ervedoza2023} gave a
constructive method for this problem under a logarithmic growth
condition on $f'$. For the single Dirichlet control in \cref{system}
with $L=1$, Bhandari, Lemoine, and M\"unch \cite{BLM2024} proved
global null controllability for bounded initial data and
$f\in C^1(\R)$ satisfying
\begin{align*}
	\limsup_{|s|\to+\infty}\frac{|f(s)|}{|s|\log^{3/2}|s|}\leq b
\end{align*}
with $b>0$ sufficiently small.

Beyond this growth range, the sign of the nonlinearity becomes
important. For distributed controls, Le Balc'h
\cite{LeBalch2020} proved global null controllability in sufficiently
large time for $f(s)=\pm |s|\log^p(2+|s|)$, $3/2\leq p<2$.
For the odd nonlinearities $f(s)=K s\log^p(2+|s|)$, his recent
preprint \cite[Theorem~1.1]{LeBalch2026} gives global null
controllability in every positive time for $K\in\R$ and
$1<p<2$. On the other hand, when the uncontrolled region contains a
ball, Fern\'andez-Cara and Zuazua
\cite[Theorem~1.1]{FernandezCara2000a} exhibited nonlinearities of
constant sign and growth $|s|\log^p(1+|s|)$, $p>2$, for which no
bounded control can prevent blow-up for some initial data. Even in the
absence of blow-up, dissipation can impose a positive control time, as
shown by Ani\c{t}a and Tataru \cite{Anita2002} for distributed
controls. For the boundary control in \cref{system} with
$f(s)=-s^3$, Coron \cite[Remark~3, p.~217]{Coron2007} gives a lower
bound on the time needed to reach a given nonzero steady-state from
zero.

However, the methods recalled above do not by themselves solve the
problem in the present setting: they do not yield the short-time
$L^2$-proximity step that is needed before \cref{tracking} can be
applied to the cubic nonlinearity. The obstruction is already visible
in the linearized potential $y^2+y\widehat y+\widehat y^2$. For fixed
$\widehat y$, truncating $y$ at height $R$ gives a bound of
order $R^2$ on this potential. Absorbing the potential term in a
Carleman estimate as in the proof of \cref{observation} introduces a
factor $\exp(CR^{4/3})$ which grows too fast for the condition
$|y|\leq R$ to be reached by taking $R$ large. The
Lebeau--Robbiano method is not directly applicable either. In the
linear heat equation, once the control has cancelled the low modes,
they remain zero during the subsequent free evolution. Here the cubic
term can regenerate them immediately: if $e_k$ denotes the $k$th
Dirichlet eigenfunction, then $(e_n+e_{2n-1})^3$ has a nonzero
component along $e_1$ for every $n\geq2$. This is why we replace
the low-frequency cancellation by a nodal prescription: we prescribe,
at a given time, the zeros of the difference of two solutions on a
larger interval, and comparison on the successive nodal intervals then
yields the required $L^2$ approximation.

\subsection{The idea of the proof}
We explain the construction for $L=1$. We shall use the steady-states
in a different way. Let $\bar y^0$ be the solution of \cref{stationary} with
$\bar y^0_x(0)=1$, extended to the real line. The functions
\begin{align*}
x\longmapsto a \bar y^0(ax),\qquad a>0,
\end{align*}
are precisely the steady-states with positive derivative at $0$.
Their successive zeros are at distance $\ell/a$, where $\ell$ is the
first positive zero of $\bar y^0$. In particular, the more zeros such a
steady-state has on a given interval, the larger its derivative at $0$.
The main point of the proof is to obtain a similar conclusion for
certain solutions depending on time.

\step{First}
We take $u=0$ for a short time, so that the state becomes a smooth
function $h$ vanishing at both ends. We extend $h$ to $(0,2)$ and
solve the equation on this larger interval with zero boundary values.
If $Y$ is the resulting solution, then $u(t)=Y(t,1)$ is a control for
the original system. Thus we have to choose the extension of $h$ on
$(1,2)$. Let $t_1$ be the time at which we have obtained $h$. We
approximate $\widehat y(t_1)$ in $L^2(0,1)$ by a function
$g\in C_c^\infty(0,1)$, extend $g$ by zero and denote by $U$ the
solution on $(0,2)$ starting from $g$ with zero boundary values.
For $t_0>0$ small enough, $U(t_0)$ is close to $\widehat y(t_1+t_0)$
on $(0,1)$. Our aim is to make
$\norm{Y(t_0)-U(t_0)}_{L^2(0,2)}$ arbitrarily small for this fixed $t_0$.

\step{Second}
We first replace $h$ by $g+b\varphi$, where $\varphi$ is a fixed
nonnegative majorant of $|h-g|$. On the right we add $n-1$ functions
with disjoint supports. We choose their coefficients so that
\begin{align}
\label{zeros}
Y(t_0,2i/n)=U(t_0,2i/n),\qquad i=1,\ldots,n-1 .
\end{align}
For a prescribed $\delta>0$, we take the largest $b\geq0$ for which
these equalities hold and $\norm{Y(t_0)-U(t_0)}_{L^2(0,2)}\leq\delta/3$.
The norm is then equal to $\delta/3$. An argument based on the maximum
principle for determinants shows that $V=Y-U$ has exactly $n-1$
interior zeros for every $t\in(0,t_0]$.

\step{Third}
If $b\leq1$, comparison on the first nodal interval of $V$ gives an upper
bound on $|Y_x(t,0)|$ independent of $n$. To see why this is impossible
for large $n$, consider the quantity suggested by \cref{firstintegral},
\begin{align}
\label{normalized}
a_n=\frac1n\bigl(Y_x^2+\tfrac12Y^4\bigr)^{1/4}.
\end{align}
We shall prove that every weak limit $a$ of these functions satisfies
\begin{align}
\label{limitproblem}
\begin{cases}
a_t=3a_{xx}, & 0<x<2,\\
a_x(t,0)=a_x(t,2)=0, & 0<t<t_0,
\end{cases}
\end{align}
and has integral $\ell$ in the space variable. In particular
$a(t,0)>0$ for $t>0$. Since $a_n(t,0)=|Y_x(t,0)|^{1/2}/n$, the
desired contradiction follows once we justify passage to the limit
at the boundary.

Let us point out a difficulty here. We know the number of zeros of
$V$, whereas the equation which leads to \cref{limitproblem} is the
one satisfied by $Y$. Indeed,
\begin{align*}
V_t=V_{xx}+V^3+3UV^2+3U^2V .
\end{align*}
The last two terms can be estimated when counting the oscillations
of $V$. This gives the integral of the normalized amplitude of $V$.
Now the two amplitudes, before division by $n$, differ by at most
$|U_x|^{1/2}+2^{-1/4}|U|$. Hence we also get the integral of $a_n$.
To prove the equation in \cref{limitproblem} we return to $Y$.

\step{Fourth}
We repeat the second and third steps with $g-b\varphi$ in place of
$g+b\varphi$. Having obtained $b>1$ in both cases, we perform the same
construction with $h$. At time $t_0$ the new solution lies between
the two preceding ones on each interval $(2i/n,2(i+1)/n)$, the order
being reversed from one interval to the next. This gives the required
smallness. A local controllability argument then allows us to reach
the trajectory $\widehat y$ exactly.

\par\emph{Organization of the paper.}\enspace
In \Cref{sec:proof-main} we reduce the problem to the unit interval
and deduce \cref{main} from an extension property and local exact
controllability to trajectories. In \Cref{sec:shooting} we prove the
extension property assuming an estimate of the derivative at $0$.
For this estimate we study the nodal intervals of $V$ in
\Cref{sec:intervals} and the two amplitudes in \Cref{sec:amplitude}.
We prove local exact controllability to trajectories in
\Cref{sec:tracking}.

\section{Proof of \texorpdfstring{\cref{main}}{the main theorem}}\label{sec:proof-main}

\subsection{Reduction to the unit interval}
Given $L$, $T$, and $y_0$ as in \cref{main}, we set
\begin{align*}
\widetilde y(t,x)=L y(L^2t,Lx),\qquad
\widetilde u(t)=L u(L^2t).
\end{align*}
Then the function
$\widetilde y$ satisfies
\begin{align*}
	\begin{cases}
		\partial_t\widetilde y
		=\partial_{xx}\widetilde y+\widetilde y^3,
		& (t,x)\in(0,T/L^2)\times(0,1), \\[2pt]
		\widetilde y(t,0)=0,\quad
		\widetilde y(t,1)=\widetilde u(t),
		&  t\in(0,T/L^2),\\[2pt]
		\widetilde y(0,x)=L\,y_0(Lx),
		& x\in(0,1).
	\end{cases}
\end{align*}
This is exactly
\cref{system} on the unit interval $(0,1)$, with initial
condition $L\,y_0(L\,\cdot)$ and final time $T/L^2$.
Conversely, a control $\widetilde u$ for this unit-interval
problem gives the control $u(t)=L^{-1}\widetilde u(t/L^2)$ for
the original problem on $(0,L)$. Applying the same change of variables
to $\widehat y$ and $\widehat u$, we see that \cref{target} is preserved.
This
change of variables also applies to \cref{mild}, since
$G_L(t,x,z)=L^{-1}G_1(t/L^2,x/L,z/L)$ and the boundary kernel scales
with the factor $L^{-2}$.

We recall two facts concerning \cref{mild}. Let
$e_k(x)=\sqrt{2}\sin(k\pi x)$, $k\geq1$.  The Fourier coefficients of
$P_1(t,\cdot)$ are $-e_k'(1)e^{-k^2\pi^2t}$ (Recall that $P_1(t,x)=-\partial_\xi G_1(t,x,1)$ is the control
kernel on the unit interval, i.e. the case $L=1$ of the kernel
$P_L$ introduced in \Cref{sec:intro}). In particular,
$\norm{P_1(t,\cdot)}_{L^2(0,1)}\leq Ct^{-3/4}$, and the boundary integral
in \cref{mild} is continuous in $L^2(0,1)$ by continuity of translations
in $L^1$ in time. For a bounded classical solution, integration by parts
gives
\begin{align*}
\frac d{dt}\langle y,e_k\rangle
=-k^2\pi^2\langle y,e_k\rangle-e_k'(1)u+\langle y^3,e_k\rangle ,
\end{align*}
where the scalar product is that of $L^2(0,1)$. Integrating this equality
and taking the initial trace in $L^2(0,1)$ gives \cref{mild}. It also
shows that two successive solutions can be joined whenever their
$L^2(0,1)$ traces agree.

Moreover, $P_1\geq0$ by positivity of $G_1$ and its zero boundary
values. Taking the stationary solution $\iota(x)=x$ of the linear
heat equation with boundary values $0$ and $1$, we get
\begin{align}
\label{lift}
0\leq\int_0^t P_1(s,x)\dd s=x-(S_1(t)\iota)(x)\leq1 .
\end{align}

Let us also check that \cref{solution} gives the notion of solution
used in \cite[pp.~215--216]{Coron2007}. For a bounded given right-hand
side, the heat formula gives a bounded distributional solution with
the prescribed initial and boundary traces. For the trace at $1$,
notice that, by \cref{lift}, the positive kernels $P_1(\cdot,x)$ have
integral $x$ on $(0,+\infty)$ and, for every $\varepsilon>0$,
\begin{align*}
\int_\varepsilon^{+\infty}P_1(s,x)\dd s
=(S_1(\varepsilon)\iota)(x)\longrightarrow0\quad\text{as }x\to1 .
\end{align*}
Thus, extending $u$ by zero, the boundary integral converges to $u$
in $L^2(0,T)$ as $x\to1$. At $0$ its trace is zero. The two other
terms have zero boundary traces by the Dirichlet heat formula.
Conversely, take a bounded distributional solution in the sense
of \cite{Coron2007} and subtract the right-hand side of \cref{mild}
with the same source $y^3$. The difference solves the homogeneous heat
equation with zero traces. Its odd reflection at both ends is a
periodic distributional solution. Indeed, the values match by the
zero boundary traces and the first derivatives in $x$ match by even
reflection, since the difference belongs to $H^2(0,1;H^{-1}(0,T))$.
Its initial trace is zero away from the reflection points, hence
everywhere in distributions by boundedness. Expanding in Fourier
series gives zero, as desired.

\subsection{Two controllability properties}
For large initial data we shall use an auxiliary Cauchy--Dirichlet
problem on the interval of length 2,
\begin{align}
\label{extended}
\begin{cases}
Y_t=Y_{xx}+Y^3, & (t,x)\in (0,t_0)\times (0,2),\\
Y(t,0)=Y(t,2)=0, &  t \in (0,t_0),\\
Y(0,x)=Y_0(x), &  x \in (0,2).
\end{cases}
\end{align}
The following proposition, proved in \Cref{sec:shooting}, concerns
the choice of $Y_0$ on the added interval.
\begin{proposition}\label{extension}
Let $h$ be a Lipschitz continuous function on $[0,1]$, with
$h(0)=h(1)=0$. Let $g\in C_c^\infty(0,1)$, extended by zero to
$(0,2)$, and let $U$ be the solution of \cref{extended} starting
from $g$. There exists $t_{h,g}>0$ such that $U$ is defined on
$[0,t_{h,g}]$ and, for every $t_0\in(0,t_{h,g}]$ and every $\delta>0$,
one can find $Y_0\in H^1_0(0,2)$ equal to $h$ on $(0,1)$ for which
the solution of \cref{extended} belongs to $C([0,t_0];H^1_0(0,2))$
and satisfies
\begin{align*}
\norm{Y(t_0)-U(t_0)}_{L^2(0,2)}<\delta.
\end{align*}
\end{proposition}
It is important that the neighborhood of the reference state in the following
proposition be measured in $L^2(0,1)$, since \cref{extension} gives
no smallness of the derivatives of $Y-U$ at time $t_0$.
\begin{proposition}\label{tracking}
For every $\tau>0$ and every $B>0$ there exists $\delta_{\tau,B}>0$
with the following property. Let $\widehat y$ be as in \cref{main}
with $L=1$, $T=\tau$, and
$\norm{\widehat y}_{L^\infty((0,\tau)\times(0,1))}\leq B$.
For every $v_0\in L^\infty(0,1)$ with
$\norm{v_0-\widehat y(0)}_{L^2(0,1)}\leq\delta_{\tau,B}$,
there exists a control $u\in L^\infty(0,\tau)$ steering
\cref{system,cubic} from $v_0$ to $\widehat y(\tau)$ in time $\tau$
with a bounded mild solution.
\end{proposition}
\subsection{Construction of the control}
Let us deduce \cref{main} from \cref{extension,tracking}.
Fix $\tau=T/2$, $B=1+\norm{\widehat y}_{L^\infty((0,T)\times(0,1))}$
and $\delta=\delta_{\tau,B}/3$. With $u=0$ the solution
starting from $y_0$ exists and is bounded on some interval $[0,t_1]$
with $0<t_1<T/4$. Indeed the right-hand side of \cref{mild} is a
contraction on a ball of $L^\infty((0,t_1)\times (0,1))$ for $t_1$ small
enough. It gives continuity in $L^2(0,1)$ at zero. By parabolic
regularization and odd reflection at the endpoints, $h=y(t_1,\cdot)$
is smooth and vanishes at 0 and 1.

Choose $g\in C_c^\infty(0,1)$ such that
$\norm{g-\widehat y(t_1)}_{L^2(0,1)}<\delta$.
Let $U$ and $t_{h,g}$ be as in \cref{extension}. By continuity of
$U$ and $\widehat y$ in $L^2$ we can take $0<t_0<\min(t_{h,g},T/4)$
so small that
\begin{align*}
\norm{U(t_0)-g}_{L^2(0,2)}
+\norm{\widehat y(t_1+t_0)-\widehat y(t_1)}_{L^2(0,1)}<\delta .
\end{align*}
We now choose $Y_0$ according to \cref{extension} and take
$u(t_1+t)=Y(t,1)$ for $0<t<t_0$. The restriction of $Y$ to $(0,1)$
is the solution starting from $h$ with this control. We have
\begin{align*}
\norm{Y(t_0)-\widehat y(t_1+t_0)}_{L^2(0,1)}
&\leq\norm{Y(t_0)-U(t_0)}_{L^2(0,2)}
+\norm{U(t_0)-\widehat y(t_1+t_0)}_{L^2(0,1)}\\
&<3\delta=\delta_{\tau,B}.
\end{align*}
We apply \cref{tracking} with the trajectory
$t\mapsto\widehat y(t_1+t_0+t)$ on $[0,\tau]$, and then take
$u=\widehat u$ up to time $T$. Here it is important that
$\delta_{\tau,B}$ was chosen before $g$ and $t_0$. Since $t_1+t_0+\tau<T$, this proves
\cref{main}.\hfill$\square$

\section{Choice of the extension}\label{sec:shooting}

\subsection{A shooting problem}
In order to prove \cref{extension}, we shall modify the initial condition only on a fixed subinterval of $(1,2)$. We first recall the regularity of solutions of \cref{extended} with respect to the initial data.

Let $t_0>0$. Denote by $\mathcal O\subset H^1_0(0,2)$ the set of all $Y_0$ for which \cref{extended} has a solution $Y\in C([0,t_0];H^1_0(0,2))$. The set $\mathcal O$ is open in $H^1_0(0,2)$, and the map
\[
\mathcal O\ni Y_0\longmapsto Y\in C([0,t_0];H^1_0(0,2))
\]
is of class $C^1$.

Indeed, $H^1_0(0,2)$ is an algebra. Since $H^1_0(0,2)\subset C([0,2])$, there is $\mathcal C>0$ such that
\[
\norm{uv}_{H^1_0(0,2)}\le \mathcal C\norm u_{H^1_0(0,2)}\norm v_{H^1_0(0,2)},
\qquad u,v\in H^1_0(0,2).
\]
The integral equation for \cref{extended} is a contraction on a short time interval whose length can be chosen uniformly on bounded sets of initial data. Differentiating this equation with respect to the initial datum in a
direction $z_0\in H_0^1(0,2)$, and proceeding on successive time
intervals, we find that the directional derivative of the map
$Y_0\mapsto Y$ in the direction $z_0$ is the solution $z$ of
the linear problem
\begin{align}
\label{linear}
\begin{cases}
	z_t=z_{xx}+q(t,x)z, & 0<t<t_0,\quad 0<x<2,\\
	z(t,0)=z(t,2)=0,\\
	z(0,x)=z_0(x),
\end{cases}
\end{align}
with $q=3Y^2$. This gives the asserted $C^1$ dependence.

Notice also that the difference $W=Y_1-Y_2$ of two solutions $Y_1$ and $Y_2$ of \cref{extended} satisfies \cref{linear} with
$
q=Y_1^2+Y_1Y_2+Y_2^2 .
$
All these solutions are smooth for positive time, up to the endpoints, by odd reflection for \cref{extended}.

We shall use the following consequence of the parabolic strong maximum
principle and of the parabolic boundary point lemma, applied to the
determinant of $k$ solutions of \cref{linear}. We say that $k$ nonnegative, nonzero functions are ordered if each is supported in one of $k$ successive closed subintervals of $[0,2]$ with disjoint interiors, in the order in which the functions are listed.
\begin{lemma}\label{determinant}
Let $q$ be continuous on $[0,t_0]\times [0,2]$ and smooth for $t>0$. Let $z_1,\ldots,z_k$ be solutions of \cref{linear} with ordered continuous initial conditions vanishing at $0$ and $2$. For $0<t\le t_0$ and $0<x_1<\cdots<x_k<2$,
\begin{align}
	\label{positive}
	\det\bigl(z_j(t,x_i)\bigr)_{1\le i,j\le k}>0 .
\end{align}
If $x_i=x_{i+1}$ and all the other inequalities are strict, the determinant is positive when row $i+1$ is replaced by $(\partial_x z_j(t,x_i))_{1\le j\le k}$.
\end{lemma}
\begin{proof}
Differentiating one row at a time, we obtain, on the simplex $0<x_1<\cdots<x_k<2$,
\[
\big[\det\bigl(z_j(t,x_i)\bigr)_{1\le i,j\le k}\big]_t=\Delta \big[\det\bigl(z_j(t,x_i)\bigr)_{1\le i,j\le k}\big]+\Bigl(\sum_{i=1}^k q(t,x_i)\Bigr)\det\bigl(z_j(t,x_i)\bigr)_{1\le i,j\le k}.
\]
It vanishes on the boundary of the simplex. At $t=0$ only the product of the diagonal entries can be nonzero, by the order of the supports. This product is nonnegative and is positive on an open set. The strong maximum principle applied to $e^{-k\norm q_\infty t}\det\bigl(z_j(t,x_i)\bigr)_{1\le i,j\le k}$ gives \cref{positive}. On the relative interior of the face $x_i=x_{i+1}$, the inward
normal derivative of $\det\bigl(z_j(t,x_i)\bigr)_{1\le i,j\le k}$ equals $\sqrt2$ times the determinant
obtained by replacing row $i+1$ with the derivative row. Since
$\det\bigl(z_j(t,x_i)\bigr)_{1\le i,j\le k}>0$ in the interior and $\det\bigl(z_j(t,x_i)\bigr)_{1\le i,j\le k}=0$ on this face, the parabolic
boundary point lemma gives the strict positivity of this normal
derivative, hence the second assertion.
\end{proof}
Fix $\psi\in C_c^\infty(0,1)$, nonnegative and not identically zero. In particular, $\psi$ is strictly positive on some open subinterval of $(0,1)$. Divide $(3/2,2)$ into $n-1$ equal intervals, $n\ge2$. We denote by $\psi_{1,n},\ldots,\psi_{n-1,n}$ the copies of $\psi$ obtained by the increasing affine changes of variable onto these intervals, extended by zero and numbered from left to right. Each $\psi_{j,n}$ is nonnegative and not identically zero, and its support is a compact subset of $(3/2,2)$. The functions $\psi_{1,n},\ldots,\psi_{n-1,n}$ are ordered on $[0,2]$, vanish at $0$ and $2$, and are nonnegative.

Let $g$ and $U$ be as in \cref{extension} and take $t_0>0$ such that
$U$ is defined on $[0,t_0]$. Put $V=Y-U$. Then
\begin{align}
\label{difference}
V_t=V_{xx}+qV,\qquad q=Y^2+YU+U^2=V^2+3UV+3U^2 .
\end{align}
Let $p$ be a nonzero Lipschitz continuous function supported in $[0,5/4]$, with $p(0)=0$. Observe that the support of $p$ is disjoint from the supports of all the $\psi_{j,n}$, and lies to the left of the support of $\psi_{1,n}$. Set
\begin{align}
\label{family}
Y_0=g+bp+\sum_{j=1}^{n-1}c_j\psi_{j,n},\qquad
(b,c)\in\R\times\R^{n-1}.
\end{align}
We want to solve \cref{zeros} for $c$ as a function of $b$. Put $\xi_i=2i/n$ for $i=0,\ldots,n$.

Let $\mathcal U\subset\R\times\R^{n-1}$ be the open set of pairs $(b,c)$ for which the solution $Y$ of \cref{extended} with initial datum \cref{family} exists on $[0,t_0]$. By the regularity fact, $\mathcal U$ is open. Consider the map
\[
F:\mathcal U\longrightarrow\R^{n-1},\qquad
F(b,c)=\bigl(V(t_0,\xi_1),\ldots,V(t_0,\xi_{n-1})\bigr).
\]
We claim that the Jacobian matrix of $F$ with respect to $c$ is invertible at every point of $\mathcal U$.

Indeed, let $(b,c)\in\mathcal U$ and let $y^j$, $j=1,\ldots,n-1$,
be the solution of \cref{linear} with $q=3Y^2$ and initial datum
$\psi_{j,n}$. Since $U$ is independent of $c$, the partial derivative
of $V(t_0,\xi_i)$ with respect to $c_j$ is $y^j(t_0,\xi_i)$.
Thus the Jacobian matrix with respect to $c$ is
$ \bigl(y^j(t_0,\xi_i)\bigr)_{1\le i,j\le n-1}.
$
This is the matrix in \cref{positive} for the last $n-1$ initial functions in \cref{family}, namely $\psi_{1,n},\ldots,\psi_{n-1,n}$, with $q=3Y^2$. These initial functions are nonnegative, nonzero, ordered on $[0,2]$, and vanish at $0$ and $2$. The potential $q=3Y^2$ is continuous on $[0,t_0]\times [0,2]$ and smooth for $t>0$. Hence \cref{determinant} applies and gives $\det \bigl(y^j(t_0,\xi_i)\bigr)_{1\le i,j\le n-1}>0$. In particular, $\bigl(y^j(t_0,\xi_i)\bigr)_{1\le i,j\le n-1}$ is invertible.

Therefore, by the implicit function theorem, near any solution of \cref{zeros} the map $c$ is a $C^1$ function of $b$. Moreover, for a given $b\in\R$ there is at most one $c\in\R^{n-1}$ such that $(b,c)\in\mathcal U$ and \cref{zeros} holds. Indeed, suppose that $(b,c)$ and $(b,c')$ both satisfy \cref{zeros}. Let $Y$ and $Y'$ be the corresponding solutions, and put $Z=Y-Y'$. Then $Z(t_0,\xi_i)=0$ for $i=1,\ldots,n-1$, and
\[
Z(0)=\sum_{j=1}^{n-1}(c_j-c'_j)\psi_{j,n}.
\]
Then $Z$ satisfies \cref{linear} with $q=Y^2+YY'+Y'^2$. Since $Y^2+YY'+Y'^2$ is continuous on $[0,t_0]\times [0,2]$ and smooth for $t>0$, \cref{determinant} applies to this linear equation. For $j=1,\ldots,n-1$, let $w_j$ be the solution of \cref{linear} with $q=Y^2+YY'+Y'^2$ and initial datum $\psi_{j,n}$. Then
$
Z=\sum\limits_{j=1}^{n-1}(c_j-c'_j)w_j .
$
Since $Z(t_0,\xi_i)=0$ for all $i$, we get
\[
\sum_{j=1}^{n-1}(c_j-c'_j)w_j(t_0,\xi_i)=0,
\qquad i=1,\ldots,n-1 .
\]
By \cref{determinant}, the matrix $\bigl(w_j(t_0,\xi_i)\bigr)_{1\le i,j\le n-1}$ is invertible. Hence $c_j-c'_j=0$ for all $j$, i.e. $c=c'$.

These assertions hold for each $n\ge2$. No estimate on the inverse matrices as $n$ tends to infinity is needed.

\begin{remark}
We shall take $p=\varphi$ and $p=-\varphi$ successively, where
$\varphi\in C^\infty([0,2])$ is nonnegative, not identically zero,
supported in $[0,5/4]$, with $\varphi(0)=0$ and $\varphi\geq|h-g|$.
In both cases the family
$
\varphi,\psi_{1,n},\ldots,\psi_{n-1,n}
$
is ordered, nonnegative, and nonzero on $[0,2]$. This is the property used in \cref{nodal}.
\end{remark}

\subsection{A priori estimates}
The implicit function theorem alone does not exclude blow-up before
time $t_0$ as $b$ increases. We now prove that a bound on the final state
keeps the parameters in a compact subset of the open set just described.
We also need an estimate of the maximum of $|Y|$ with an exponent
strictly less than $3/2$.

For $v\in H^1_0(0,2)$ put
\begin{align*}
\E(v)=\frac12\int_0^2 v_x^2\dd x-\frac14\int_0^2 v^4\dd x.
\end{align*}
Multiplying \cref{extended} by $Y_t$, integrating by parts and using
continuity in $H^1_0(0,2)$ at $t=0$, we obtain
\begin{align}
\label{energy}
\E(Y(t))+\int_0^t\norm{Y_t(s)}_{L^2(0,2)}^2\dd s=\E(Y_0).
\end{align}
\begin{lemma}\label{bounds}
Let $t_0,\delta>0$. Assume that the solution of
\cref{extended} with initial condition \cref{family} exists up to time
$t_0$ and that $\norm{Y(t_0)}_{L^2(0,2)}\leq\delta$. There is a constant $\mathcal C>0$
depending only on $t_0,\delta,g,p$, and $\psi$ such that
\begin{align}
\label{massbound}
\sup_{0\leq t\leq t_0}\norm{Y(t)}_{L^2(0,2)} &\leq \mathcal Cn,\\
\label{action}
\sup_{0\leq t\leq t_0}|\E(Y(t))|+\int_0^{t_0}\norm{Y_t(t)}_{L^2(0,2)}^2\dd t
&\leq \mathcal Cn^4,\\
\label{peak}
\norm{Y}_{L^\infty((0,t_0)\times (0,2))}&\leq \mathcal Cn^{10/7}.
\end{align}
For fixed $n$ the set of all $(b,c)$ satisfying these existence and
terminal norm conditions is compact.
\end{lemma}
\begin{proof}
\emph{First step.} For  any $v\in H^1_0(0,2)$,
integration of $(v^2)'$ gives
$\norm v_{L^\infty(0,2)}^2\leq2\norm v_{L^2(0,2)}\norm{v_x}_{L^2(0,2)}$. In particular,
\begin{align}
\label{interpolation}
\int_0^2 v^4\dd x\leq2\norm v_{L^2(0,2)}^3\norm{v_x}_{L^2(0,2)}.
\end{align}
It follows that $\E(Y(t_0))\geq-\mathcal C\delta^6$. On the other
hand, $g+bp$ belongs to the fixed finite-dimensional space spanned
by $g$ and $p$. On this space the $L^2$ norm of the derivative is
bounded by a constant times the $L^2$ norm of the function, and the
same is true for the $L^\infty$ norm. The supports of the functions
$\psi_{j,n}$ are disjoint from one another and from $[0,5/4]$.
Rescaling each of them gives
\begin{align*}
\norm{(Y_0)_x}_{L^r(0,2)}\leq \mathcal Cn\norm{Y_0}_{L^r(0,2)},
\qquad r=2,\,+\infty .
\end{align*}
Hence
\begin{align*}
-\mathcal C\delta^6\leq\E(Y_0)\leq \mathcal Cn^2\norm{Y_0}_{L^2(0,2)}^2-\frac18\norm{Y_0}_{L^2(0,2)}^4 .
\end{align*}
This gives $\norm{Y_0}_{L^2(0,2)}\leq \mathcal Cn$ and, by \cref{energy}, also
\cref{action}.

Set $\rho(t)=\norm{Y(t)}_{L^2(0,2)}^2$. Multiplication of the equation by $2Y$
yields
\begin{align}
\label{massderivative}
\rho'=\int_0^2 Y^4\dd x-4\E(Y)\geq\frac12 \rho^2-\mathcal Cn^4.
\end{align}
If $\rho$ exceeded a sufficiently large multiple of $n^2$, it would
increase from that time up to $t_0$, in contradiction with
$\rho(t_0)\leq\delta^2$. This proves \cref{massbound}. Using
\cref{interpolation} once more, we have
\begin{align*}
\norm{Y_x}_{L^2(0,2)}^2\leq \mathcal Cn^4+\mathcal Cn^3\norm{Y_x}_{L^2(0,2)},
\end{align*}
so $\sup_t\norm{Y_x(t)}_{L^2(0,2)}\leq \mathcal Cn^3$. For fixed $n$, the bound on
$\norm{Y_0}_{L^2(0,2)}$ bounds all the coefficients in \cref{family},
since $p\neq0$ and $g$ is fixed.
The uniform $H^1_0(0,2)$ bound permits us to pass to the limit along any
converging sequence of parameters by continuous dependence on successive
intervals of a common positive length. The limit solution is still
defined at $t_0$ and has final norm at most $\delta$. This proves
compactness.

\step{Second}
Let $M=\max_{[0,t_0]\times [0,2]}|Y|$. The preceding estimates
give $M\leq \mathcal Cn^2$. We can suppose that $M\geq n$. We claim that
\begin{align}
\label{gradient}
\norm{Y_x(t)}_{L^\infty(0,2)}\leq \mathcal CM^2,\qquad 0\leq t\leq t_0.
\end{align}
Indeed, by odd periodic extension the derivative of the heat semigroup
has norm at most $\mathcal Cr^{-1/2}$ on $L^\infty(0,2)$ at time $r>0$. Starting
the integral equation at $t-M^{-2}$, we bound its differentiated
initial term by $\mathcal CM^2$ and its integral term by
$\mathcal CM^3\int_0^{M^{-2}}r^{-1/2}\dd r$. If $t<M^{-2}$, start at zero
and use $\norm{(Y_0)_x}_{L^\infty(0,2)}\leq Cn\norm{Y_0}_{L^\infty(0,2)}\leq \mathcal CM^2$
for the first term. This proves \cref{gradient}.

Let $t_*$ be a time at which $M$ is attained. By \cref{gradient}
there is an interval $I_*$ of length $c/M$ on which
$|Y(t_*,x)|\geq M/2$. It follows from \cref{action} that
\begin{align*}
\norm{Y(t)-Y(t_*)}_{L^2(0,2)}\leq \mathcal Cn^2|t-t_*|^{1/2}.
\end{align*}
Consequently $\int_{I_*}Y(t,x)^2\dd x\geq c_1M$ whenever
$|t-t_*|\leq c_2M/n^4$ and $0\leq t\leq t_0$, for some $c_1,c_2>0$
independent of $n$. Since $M\leq \mathcal Cn^2$, we can take $c_2$ so small
that this set of times has length at least $c_2M/n^4$, even if
$t_*=0$ or $t_0$. By \cref{action} there is a positive time in this
set at which $\norm{Y_t}_{L^2(0,2)}\leq \mathcal Cn^4/\sqrt M$. At that time, the Cauchy--Schwarz inequality on $I_*$ and
\cref{massderivative} give, for a constant $c_3>0$ depending only on
the constants in \cref{gradient,action} and independent of $n$,
\begin{align*}
	c_3M^3\leq\int_0^2 Y^4\dd x
	=4\E(Y)+2\int_0^2 YY_t\dd x
	\leq \mathcal Cn^4+\frac{\mathcal Cn^5}{\sqrt M}.
\end{align*}
Thus either $M^3\leq \mathcal Cn^4$ or $M^{7/2}\leq \mathcal Cn^5$, which gives
\cref{peak}.
\end{proof}

\subsection{The zeros of a difference of two solutions}
The special choice of the observations at time $t_0$ gives information
on the difference of the two solutions for the whole time interval.
We state the following lemma for \cref{linear} since we shall apply
it to several pairs of solutions.

\begin{lemma}\label{nodal}
Let $q$ be as in \cref{determinant}. Let $V$ be a solution of
\cref{linear} with initial condition
\begin{align*}
V(0)=b\varphi+\sum_{j=1}^{n-1}c_j\psi_{j,n},
\end{align*}
where $b>0$ and $\varphi$ is a continuous, nonnegative, nonzero
function supported in $[0,5/4]$ with $\varphi(0)=0$. Assume that
\begin{align}
\label{vanishing}
V(t_0,\xi_i)=0,\qquad 1\leq i<n .
\end{align}
Then $(-1)^jc_j>0$ for $1\leq j<n$. For every $t\in(0,t_0]$,
$V(t,\cdot)$ has exactly $n-1$ zeros in $(0,2)$. All the zeros in
$[0,2]$ are simple and $V$ is positive on the first nodal interval.
\end{lemma}
\begin{proof}
Let $\phi_0$ be the solution of \cref{linear} with initial condition
$\varphi$ and, for $1\leq j<n$, let $\phi_j$ be the solution with
initial condition $\psi_{j,n}$. We take the same potential $q$ for
all these solutions. By uniqueness we have, for $0\leq t\leq t_0$,
\begin{align}
	\label{representation}
	V(t,x)=b\phi_0(t,x)+\sum_{j=1}^{n-1}c_j\phi_j(t,x).
\end{align}

\step{First}
At time $t=t_0$ and at the points $\xi_i=2i/n$, $1\le i\le n-1$, consider the $(n-1)\times n$ matrix
$\bigl(\phi_j(t_0,\xi_i)\bigr)_{1\le i\le n-1,0\le j\le n-1}.
$
For each $j\in\{0,\ldots,n-1\}$, delete the $j$-th column of $\bigl(\phi_j(t_0,\xi_i)\bigr)_{1\le i\le n-1,0\le j\le n-1}$
and denote the determinant of the resulting $(n-1)\times(n-1)$ matrix by $\Delta_j$. After any column is deleted, the remaining $n-1$ initial data are still ordered, nonnegative, nonzero, and vanish at the endpoints. Hence \cref{determinant}, applied to these $n-1$ solutions and to the points
$
0<\xi_1<\cdots<\xi_{n-1}<2,
$
gives
\[
\Delta_j>0,\qquad j=0,\ldots,n-1.
\]
Thus $\bigl(\phi_j(t_0,\xi_i)\bigr)_{1\le i\le n-1,0\le j\le n-1}$ has rank $n-1$, and its kernel is one-dimensional and generated by the cofactor vector
$
v=\bigl((-1)^j\Delta_j\bigr)_{0\le j\le n-1}.
$

By \cref{vanishing} and \cref{representation},
\[
b\phi_0(t_0,\xi_i)+\sum_{j=1}^{n-1}c_j\phi_j(t_0,\xi_i)=V(t_0,\xi_i)=0,
\qquad 1\le i\le n-1.
\]
Hence the coefficient vector $(b,c_1,\ldots,c_{n-1})$ belongs to $\ker \bigl(\phi_j(t_0,\xi_i)\bigr)_{1\le i\le n-1,0\le j\le n-1}$. Since $b>0$ and $v_0=\Delta_0>0$, there exists $\lambda>0$ such that
$
(b,c_1,\ldots,c_{n-1})=\lambda v.
$
Therefore
\[
c_j=\lambda(-1)^j\Delta_j,\qquad 1\le j\le n-1,
\]
and consequently
\[
(-1)^jc_j=\lambda\Delta_j>0,\qquad 1\le j<n.
\]
This proves the first assertion.

\step{Second}
Fix $t_1\in(0,t_0]$. Suppose that $V(t_1,\cdot)$ has $n$ distinct interior zeros
$
0<x_1<\cdots<x_n<2.
$
Then \cref{determinant}, applied to the $n$ solutions $\phi_0,\ldots,\phi_{n-1}$ and to these $n$ points, shows that the matrix
$
\bigl(\phi_j(t_1,x_i)\bigr)_{1\le i\le n,0\le j\le n-1}
$
has positive determinant and is therefore invertible. However, by \cref{representation} and $V(t_1,x_i)=0$, the nonzero vector $(b,c_1,\ldots,c_{n-1})$ belongs to the kernel of this matrix, a contradiction. Thus $V(t_1,\cdot)$ has at most $n-1$ distinct interior zeros.

\step{Third}
First let $0<t_1<t_0$.
Note that $V(t_1,\cdot)\not\equiv0$. Otherwise, forward uniqueness
for the linear equation gives $V(t_0)\equiv0$. Evaluating
\cref{representation} at $n$ distinct points and applying
\cref{determinant} then yields $b=c_1=\cdots=c_{n-1}=0$,
contradicting $b>0$.

Suppose that $V(t_1,\cdot)$ has fewer than $n-1$ sign changes in $(0,2)$. Let the number of sign changes be $m\le n-2$, and divide $(0,2)$ at these sign-change points into
$
k=m+1\le n-1
$
maximal intervals on each of which $V(t_1,\cdot)$ has a fixed sign. Extend the absolute values of $V(t_1,\cdot)$ on these intervals by zero. This gives $k$ continuous, nonnegative, nonzero functions
$
g_1,\ldots,g_k
$
which vanish at the endpoints and are ordered.

Starting at time $t_1$, solve the linear equation \cref{linear} with potential $q$ and initial data $g_i$, and denote the solutions by $w_i$, $i=1,\ldots,k$. Since $V$ satisfies the same linear equation and
\[
V(t_1,\cdot)=\sum_{i=1}^k \varepsilon_i g_i,
\qquad \varepsilon_i\in\{-1,+1\},
\]
linear superposition gives, for all $t_1\le t\le t_0$,
$
V(t,\cdot)=\sum\limits_{i=1}^k \varepsilon_i w_i(t,\cdot).
$
At time $t_0$, evaluate at the first $k$ points $\xi_1,\ldots,\xi_k$. Since $k\le n-1$, these points lie in $(0,2)$ and are increasing, and $V(t_0,\xi_r)=0$ yields
\[
\sum_{i=1}^k \varepsilon_i w_i(t_0,\xi_r)=0,
\qquad r=1,\ldots,k.
\]
However, \cref{determinant}, applied to the ordered initial data $g_1,\ldots,g_k$ and to the points $\xi_1<\cdots<\xi_k$, shows that the matrix
$
\bigl(w_i(t_0,\xi_r)\bigr)_{1\le r,i\le k}
$
is invertible. Hence $\varepsilon_1=\cdots=\varepsilon_k=0$, a contradiction. Therefore $V(t_1,\cdot)$ has at least $n-1$ sign changes.

Combining the second and third steps, we see that, for $0<t_1<t_0$, $V(t_1,\cdot)$ has exactly $n-1$ distinct zeros in $(0,2)$, and each of them is a sign-change point. At $t_1=t_0$, the $n-1$ distinct zeros are given by \cref{vanishing} and the second step excludes any others.

\step{Fourth}
Fix $t_1\in(0,t_0]$. Suppose that some interior zero $z$ is multiple, so that
$
V(t_1,z)=V_x(t_1,z)=0.
$
List the $n-1$ interior zeros in increasing order and repeat $z$ once. This gives $n$ points
$
0<x_1\le\cdots\le x_n<2,
$
with exactly one equality $x_i=x_{i+1}=z$ and all other inequalities strict. By the last assertion of \cref{determinant}, after replacing row $i+1$ by the derivative row, the matrix
$
\bigl(\phi_j(t_1,x_r)\bigr)_{1\le r\le n,0\le j\le n-1}
$
(with the repeated point replaced by $\partial_x\phi_j(t_1,z)$ in row $i+1$) has positive determinant and is therefore invertible. But by \cref{representation}, for every row that was not replaced,
\[
b\phi_0(t_1,x_r)+\sum_{j=1}^{n-1}c_j\phi_j(t_1,x_r)
=V(t_1,x_r)=0,
\]
and in the derivative row,
\[
b\partial_x\phi_0(t_1,z)+\sum_{j=1}^{n-1}c_j\partial_x\phi_j(t_1,z)
=V_x(t_1,z)=0.
\]
Thus the nonzero vector $(b,c_1,\ldots,c_{n-1})$ belongs to the kernel of an invertible matrix, a contradiction. Hence all interior zeros are simple.

Since the interior zeros are simple, the implicit function theorem implies that these interior zeros are smooth functions of $t>0$.

\step{Fifth}
Choose points
$
x_0<x_1<\cdots<x_{n-1}
$
such that $x_0$ lies in the support of $\varphi$ with $\varphi(x_0)>0$, and $x_j$ lies in the support of $\psi_{j,n}$ with $\psi_{j,n}(x_j)>0$ for $1\le j\le n-1$. Since the supports are disjoint and ordered, at $t=0$ we have
$
V(0,x_0)=b\varphi(x_0)>0,
$
while for $j\ge1$,
$
V(0,x_j)=c_j\psi_{j,n}(x_j),
$
whose sign is $(-1)^j$. Hence
$
V(0,x_0),V(0,x_1),\ldots,V(0,x_{n-1})
$
have alternating signs, starting with a positive sign. By continuity at time zero, for sufficiently small $t>0$ the signs at these points remain alternating. The intermediate value theorem therefore gives at least one zero in each interval $(x_{j-1},x_j)$, $j=1,\ldots,n-1$. Since we already know that there are exactly $n-1$ interior zeros, these are all the zeros, and there is no zero in $(0,x_0)$. Hence, for sufficiently small $t>0$, $V(t,\cdot)>0$ on the first nodal interval.

The zeros are simple and depend continuously on $t$, so the sign on the first nodal interval is locally constant in $t\in(0,t_0]$. Since $(0,t_0]$ is connected, it remains positive throughout. This proves that $V$ is positive on the first nodal interval.

\step{Sixth}
Fix $t_1\in(0,t_0]$. The first nodal interval $(0,r_1(t_1))$ contains a one-sided neighborhood $(0,\delta)$ on which $V(t_1,\cdot)>0$, while $V(t_1,0)=0$. By continuity of the zeros, there is a parabolic neighborhood of $t_1$ in which $V>0$ and $V=0$ on $x=0$. Applying the boundary point lemma (Hopf's lemma) to \cref{linear} gives
$
V_x(t_1,0)>0.
$
Thus $0$ is a simple zero. At $x=2$, the last nodal interval has a fixed sign. If this sign is negative, apply the same boundary point lemma to $-V$. Otherwise apply it to $V$. Both functions satisfy the same linear equation. In either case,
$
V_x(t_1,2)\neq0.
$
Thus $2$ is also a simple zero.

In conclusion, for every $t\in(0,t_0]$, the function $V(t,\cdot)$ has exactly $n-1$ interior zeros, all zeros (including $0$ and $2$) are simple, and $V$ is positive on the first nodal interval.
\end{proof}
The following estimate of the derivative at $0$ is the essential
part of our proof. We shall establish it in \Cref{sec:intervals,sec:amplitude}.
\begin{proposition}\label{slope}
Fix $t_0,\delta>0$ and let $U$ be the solution of \cref{extended}
on $[0,t_0]$ starting from a fixed $g\in C_c^\infty(0,1)$ extended
by zero. Let $Y=Y_n$ be solutions of \cref{extended} in
$C([0,t_0];H^1_0(0,2))$ for a sequence of integers $n$ tending to infinity.
Suppose that \cref{massbound,action,peak} hold with a constant independent
of $n$, and that $\norm{Y_n(t_0)-U(t_0)}_2=\delta$. Assume that for each
$t\in(0,t_0]$ the function $Y_n(t,\cdot)-U(t,\cdot)$ has precisely
$n-1$ interior zeros and that all its zeros, including $0$ and $2$,
are simple.
Then, for every $0<\alpha<\beta<t_0$,
\begin{align}
\label{slopebound}
\liminf_{n\to\infty}\frac1n
\int_\alpha^\beta |Y_{n,x}(t,0)|^{1/2}\dd t>0.
\end{align}
\end{proposition}
\subsection{Comparison and conclusion}
We are now in a position to prove \cref{extension}, assuming
\cref{slope}. Extend $h$ by zero to $(0,2)$. If $h=g$, take $Y_0=g$
and $t_{h,g}$ small enough for $U$ to exist. Otherwise choose
$\varphi\in C^\infty([0,2])$, supported in $[0,5/4]$, with
$\varphi(0)=0$ and $\varphi\geq|h-g|$. For example, take
$\varphi(x)=Cx\chi(x)$, where $\chi$ is a nonnegative smooth cut-off
function equal to $1$ on $[0,1]$ and to $0$ on $[5/4,2]$, and take
$C$ larger than the Lipschitz constant of $h-g$.

For $\sigma=1$ or $-1$, let $U^\sigma$ be the solution of
\cref{extended} starting from $g+\sigma\varphi$. We write $+$ and $-$ as superscripts
for $\sigma=1$ and $\sigma=-1$, respectively. Choose $t_{h,g}>0$
so small that $U$, $U^{+}$ and $U^{-}$ exist on $[0,t_{h,g}]$.
Their derivatives in $x$ are bounded there by the heat kernel
estimate used in \cref{gradient}. By the maximum principle,
\begin{align}
\label{order}
U^{-}(t,x)\leq U(t,x)\leq U^{+}(t,x),\qquad
0\leq t\leq t_{h,g},\quad 0\leq x\leq2 .
\end{align}
We fix $t_0\in(0,t_{h,g}]$ and $\delta>0$.

\step{First}
Take $p=\sigma\varphi$ in \cref{family}. Maximize $b\geq0$ subject to
\cref{zeros} and
\begin{align}
\label{smallcomparison}
\norm{Y(t_0)-U(t_0)}_{L^2(0,2)}\leq\delta/3
\end{align}
among solutions defined on $[0,t_0]$. Notice that \cref{smallcomparison}
gives $\norm{Y(t_0)}_2\leq\norm{U(t_0)}_2+\delta/3$. Hence, by
\cref{bounds} and continuity of the observations, the maximum
$b_n^\sigma$ is attained. It is positive, since the implicit function
theorem applies at $(b,c)=(0,0)$, for which $Y=U$. Let $Y_n^\sigma$
denote a solution at the maximum. Necessarily
\begin{align*}
\norm{Y_n^\sigma(t_0)-U(t_0)}_{L^2(0,2)}=\delta/3 .
\end{align*}
Otherwise the same implicit function theorem would allow us to
increase $b$ while keeping \cref{smallcomparison}.

We claim that $b_n^\sigma>1$ for all sufficiently large $n$. Suppose,
by contradiction, that $b_n^\sigma\leq1$ along a subsequence. Put
$V_n=\sigma(Y_n^\sigma-U)$. By \cref{difference}, $V_n$ satisfies
\cref{linear} with potential $(Y_n^\sigma)^2+Y_n^\sigma U+U^2$ and
\begin{align*}
V_n(0)=b_n^\sigma\varphi+\sum_{j=1}^{n-1}\sigma c_j\psi_{j,n}.
\end{align*}
By \cref{nodal}, $V_n$ has exactly $n-1$ simple interior zeros
for each $t\in(0,t_0]$, both endpoints are simple zeros and $V_n$
is positive on the first nodal interval $(0,r_1(t))$.

Choose $x_*\in(3/2,2)$ such that $\psi_{1,n}(x_*)>0$.
Since $\sigma c_1<0$ by \cref{nodal}, we have $V_n(t,x_*)<0$ for
all sufficiently small $t>0$. Hence $r_1(t)<x_*$ for such $t$.
On $[0,x_*]$ only the first of the functions $\psi_{j,n}$ can be
nonzero. Since $b_n^\sigma\leq1$, we get
\begin{align*}
V_n(0,x)\leq\varphi(x)=\sigma(U^\sigma(0,x)-U(0,x)),
\qquad 0\leq x\leq x_* .
\end{align*}
Put $w=\sigma(Y_n^\sigma-U^\sigma)$. By continuity at $t=0$ in
$H^1_0(0,2)$, hence in $C([0,2])$, we obtain
\begin{align*}
\lim_{\varepsilon\downarrow0}
\sup_{0\leq x\leq r_1(\varepsilon)}w(\varepsilon,x)_+=0 .
\end{align*}
Moreover $w(t,0)=0$ and, by \cref{order},
\begin{align*}
w(t,r_1(t))=\sigma(U(t,r_1(t))-U^\sigma(t,r_1(t)))\leq0 .
\end{align*}
On the moving interval $w$ satisfies $w_t-w_{xx}=qw$, where
$q=(Y_n^\sigma)^2+Y_n^\sigma U^\sigma+(U^\sigma)^2$. For
$0<\varepsilon<t\leq t_0$ we apply the maximum principle to
$e^{-\norm q_\infty(s-\varepsilon)}w(s,x)$ on
$\{\varepsilon<s<t,\ 0<x<r_1(s)\}$. This gives
\begin{align*}
w(t,x)\leq e^{\norm q_\infty(t-\varepsilon)}
\sup_{0\leq z\leq r_1(\varepsilon)}w(\varepsilon,z)_+,
\qquad 0<x<r_1(t).
\end{align*}
Letting $\varepsilon$ tend to zero for fixed $n$, we conclude that
\begin{align*}
0<\sigma(Y_n^\sigma-U)\leq \sigma(U^\sigma-U),
\qquad 0<x<r_1(t),\quad 0<t\leq t_0 .
\end{align*}
Since all three solutions vanish at $x=0$, we have
\begin{align*}
0<\sigma(Y_{n,x}^\sigma(t,0)-U_x(t,0))
\leq\sigma(U_x^\sigma(t,0)-U_x(t,0)).
\end{align*}
Thus $|Y_{n,x}^\sigma(t,0)|$ is bounded independently of $n$.
By \cref{bounds,nodal} the hypotheses of \cref{slope} hold with
$\delta/3$ in place of $\delta$. This gives the desired contradiction.

\step{Second}
Fix $n$ such that $b_n^{+}>1$ and $b_n^{-}>1$. We now take
$p=h-g$ in \cref{family} and maximize $b$ in $[0,1]$ subject to
\cref{zeros} and $\norm{Y(t_0)-U(t_0)}_2\leq\delta$. As before,
the maximum is attained. Denote a maximizing solution by $Z$.
For $\sigma=1,-1$ consider
\begin{align*}
V^\sigma=\sigma(Y_n^\sigma-Z).
\end{align*}
This function satisfies \cref{linear} with potential
$(Y_n^\sigma)^2+Y_n^\sigma Z+Z^2$. Its initial condition is the sum
of $b_n^\sigma\varphi-\sigma b(h-g)$ and a linear combination of
the $\psi_{j,n}$. Since
\begin{align*}
b_n^\sigma\varphi-\sigma b(h-g)\geq(b_n^\sigma-1)\varphi,
\end{align*}
the first function is nonnegative, not identically zero and supported
in $[0,5/4]$. Moreover $V^\sigma(t_0,\xi_i)=0$ for $1\leq i<n$.
Applying \cref{nodal} to $V^\sigma$, we obtain
\begin{align*}
(-1)^i V^\sigma(t_0,x)>0,\qquad \xi_i<x<\xi_{i+1},\quad 0\leq i<n .
\end{align*}
Consequently $Z(t_0,x)$ lies between $Y_n^{+}(t_0,x)$ and
$Y_n^{-}(t_0,x)$ for every $x\in[0,2]$. By \cref{smallcomparison},
\begin{align*}
\norm{Z(t_0)-U(t_0)}_2
&\leq\norm{Y_n^{+}(t_0)-U(t_0)}_2
+\norm{Y_n^{-}(t_0)-U(t_0)}_2\\
&\leq 2\delta/3<\delta .
\end{align*}
If $b<1$, the implicit function theorem and this strict inequality
allow us to increase $b$ while keeping both constraints. Hence $b=1$.
Taking $Y_0=Z(0)$
proves \cref{extension}.\hfill$\square$

\section{Estimates on the nodal intervals}\label{sec:intervals}

\subsection{An observation at a moving zero}
We now prove \cref{slope}. Throughout this section and the next one,
$Y=Y_n$ and $U$ satisfy its hypotheses. Put $V=Y-U$ and let $q$
be as in \cref{difference}. We denote the zeros of $V(t,\cdot)$ by
\begin{align*}
0=r_0(t)<r_1(t)<\cdots<r_n(t)=2.
\end{align*}
The zeros are smooth functions of $t>0$. The difficulty is that a nodal interval
may contain very little of the $L^2$ norm of $V$. We shall estimate
from below the quantities
\begin{align}
\label{pieces}
\rho_j(t)=\int_{r_{j-1}(t)}^{r_j(t)}V(t,x)^2\dd x,\qquad 1\leq j\leq n .
\end{align}
The constants below are independent of $n$ and $j$. They may depend on
$t_0,\delta$, the constants in \cref{massbound,action,peak}, the fixed solution $U$, and the fixed
time intervals.

Let $0<\beta<t_0$, and let $I_0$ be the interval with
the same midpoint as $(\beta,t_0)$ and half its length. Write
$M=\norm q_{L^\infty((0,t_0)\times (0,2))}^{1/2}$. We first show that observing
$V_x$ at any one of the interior zeros over $(\beta,t_0)$ suffices to estimate
$V$ on $I_0\times(0,2)$.
\begin{lemma}\label{observation}
For $\gamma=r_i$, $1\leq i<n$, we have
\begin{align}
\label{moving}
\norm V_{L^2(I_0\times (0,2))}
\leq \mathcal C\exp\bigl(\mathcal C(1+M^{4/3})\bigr) \int_{\beta}^{t_0} |V_x(t,\gamma(t))|\dd t,
\end{align}
where $\mathcal C$ depends only on $t_0-\beta$.
\end{lemma}
\begin{proof}
\emph{First step.}  For $t\in (\beta,t_0)$, let $W$ be equal
to $V$ on $(0,\gamma(t))$ and to zero on $(\gamma(t),3)$. Extend
$q$ by zero on $(2,3)$. In the sense of distributions we have
\begin{align}
\label{cut}
\begin{cases}
W_t-W_{xx}=qW+\nu, & (t,x)\in  (\beta,t_0)\times (0,3),\\
W(t,0)=W(t,3)=0, &  t \in  (\beta,t_0),
\end{cases}
\end{align}
where $\nu$ is the signed measure defined by
\begin{align*}
\int_{\beta}^{t_0}\int_0^3\zeta\dd\nu
   =\int_{\beta}^{t_0} V_x(t,\gamma(t))\zeta(t,\gamma(t))\dd t.
\end{align*}
Indeed, the term containing $\gamma'$ in $W_t$ vanishes since
$V(t,\gamma(t))=0$, and the jump of $W_x$ at $\gamma(t)$ is
$-V_x(t,\gamma(t))$. The same computation with Dirichlet eigenfunctions
as test functions gives the heat integral formula with
$W(\beta)\in H^1_0(0,3)$.

Let $z$ solve the heat equation on $(0,3)$ with right-hand side $\nu$
and zero initial and boundary values. For the kernel $G_3$ we have,
if $0<s\leq t_0-\beta$ and $0<\xi\leq2$,
\begin{align*}
\norm{G_3(s,\cdot,\xi)}_{L^2(0,3)}\leq \mathcal Cs^{-1/4},\qquad
|\partial_xG_3(s,3,\xi)|\leq \mathcal C.
\end{align*}
The first estimate follows from the sine expansion. For the second
one, use the expression of $G_3$ as a sum of reflected Gaussians.
The distance of every image of $\xi$ from $3$ is at least $1$. Since
$s^{-1/4}$ belongs to $L^2(0,t_0-\beta)$, Minkowski's inequality applied
to the heat potential of $\nu$ yields
\begin{align}
\label{potential}
\norm z_{L^2((\beta,t_0)\times (0,3))}+\norm{z_x(\cdot,3)}_{L^2(\beta,t_0)}
   \leq \mathcal C\int_{\beta}^{t_0}|V_x(t,\gamma(t))|\dd t .
\end{align}

Put $v=W-z$. By \cref{cut}, $v_t-v_{xx}=q(v+z)\in L^2((\beta,t_0)\times (0,3))$.
Hence
\begin{align*}
v\in H^1(\beta,t_0;L^2(0,3))\cap L^2(\beta,t_0;H^2(0,3)\cap H^1_0(0,3)).
\end{align*}
Indeed, for the $k$th sine coefficient $v_k$ and the corresponding
eigenvalue $\lambda_k$ of the negative Dirichlet Laplacian,
\begin{align*}
\int_{\beta}^{t_0}|v_k'+\lambda_k v_k|^2\dd t
=\int_{\beta}^{t_0}(|v_k'|^2+\lambda_k^2|v_k|^2)\dd t +\lambda_k[|v_k|^2]_\beta^{t_0}.
\end{align*}
Sum over $k$ and use $v(\beta)=W(\beta)\in H^1_0(0,3)$. Moreover,
$W$ vanishes on $(\beta,t_0)\times(2,3)$, and hence $v_x(t,3)=-z_x(t,3)$.

\step{Second}
We give the Carleman estimate needed to keep track of the dependence on
$M$. Let
\begin{align*}
\theta(t)=\frac1{(t-\beta)(t_0-t)},\qquad
\phi(t,x)=\bigl[(x+1)^2-17\bigr]\theta(t).
\end{align*}
All double integrals in this proof are over $(\beta,t_0)\times (0,3)$. For $s$
large enough, depending only on $t_0-\beta$, we claim that
\begin{align}
\label{carleman}
&s^3\int_\beta^{t_0}\int_0^{3}\theta^3 e^{2s\phi}v^2\dd x\dd t \notag\\
&\leq \mathcal C\int_\beta^{t_0}\int_0^{3} e^{2s\phi}|v_t-v_{xx}|^2\dd x\dd t +\mathcal C\int_\beta^{t_0} s\phi_x(t,3)e^{2s\phi(t,3)}v_x(t,3)^2\dd t.
\end{align}
First suppose that $v$ is smooth and vanishes at the two endpoints.
Put $w=e^{s\phi}v$ and write $e^{s\phi}(v_{xx}-v_t)=\mathcal P_1w+\mathcal P_2w$, where
\begin{align*}
\mathcal P_1w&=w_{xx}+(s^2\phi_x^2+s\phi_t)w,\\
\mathcal P_2w&=-w_t-2s\phi_xw_x-s\phi_{xx}w .
\end{align*}
Since $w=w_t=0$ on the lateral boundary and the weight decays
exponentially at the time endpoints, integration by parts gives
\begin{align*}
2\int_\beta^{t_0}\int_0^{3} \mathcal P_1w\,\mathcal P_2w\dd x\dd t
&=4s\int_\beta^{t_0}\int_0^{3}\phi_{xx}w_x^2\dd x\dd t-2s\int_{\beta}^{t_0}[\phi_xw_x^2]_{x=0}^{x=3}\dd t\\
&\quad+\int_\beta^{t_0}\int_0^{3}(4s^3\phi_x^2\phi_{xx}+4s^2\phi_x\phi_{xt} +s\phi_{tt}-s\phi_{xxxx})w^2 \dd x\dd t.
\end{align*}
Now $\phi_x\geq2\theta$, $\phi_{xx}=2\theta$ and $\phi_{xxxx}=0$.
As $|\theta'|\leq \mathcal C\theta^2$ and $|\theta''|\leq \mathcal C\theta^3$, the
coefficient of $w^2$ is bounded from below by $cs^3\theta^3$ for
large $s$. The term at $x=0$ is nonnegative. Using
$$2\int_\beta^{t_0}\int_0^{3}\mathcal P_1w\,\mathcal P_2w\dd x\dd t\leq\int_\beta^{t_0}\int_0^{3}|\mathcal P_1w+\mathcal P_2w|^2\dd x\dd t$$ and
$w_x(t,3)=e^{s\phi(t,3)}v_x(t,3)$ gives \cref{carleman}.
Approximation by finite sine sums with smooth time coefficients in
these spaces proves the estimate for $v$, including convergence of
the trace of $v_x$ at $x=3$ in $L^2(\beta,t_0)$.

\step{Third}
Since $|q|\leq M^2$, the first term on the right in \cref{carleman}
is at most
\begin{align*}
2\mathcal CM^4\int_\beta^{t_0}\int_0^{3} e^{2s\phi}v^2\dd x\dd t+2\mathcal CM^4\int_\beta^{t_0}\int_0^{3} e^{2s\phi}z^2 \dd x\dd t.
\end{align*}
Take $s=\mathcal C_0(1+M^{4/3})$. As $\inf\limits_{(\beta,t_0)}\theta>0$, we can choose $\mathcal C_0$
depending only on $t_0-\beta$ so that the first integral with its coefficient
is absorbed on the left. At $x=3$ we have $\phi=-\theta$ and
$s\phi_xe^{2s\phi}=8s\theta e^{-2s\theta}\leq \mathcal C$. On $I_0\times (0,3)$,
$\phi$ is bounded from below. Thus \cref{potential,carleman} give
\cref{moving} with $W=v+z$ in place of $V$ on the left, absorbing
the polynomial factor in the exponential. Apply the same argument to
$V(t,2-x)$ at $2-\gamma(t)$. The integral on the right is unchanged
and the two pieces cover $(0,2)$, which proves \cref{moving}.
\end{proof}

\subsection{A lower bound on each nodal interval}
We use \cref{observation} to bound $\rho_j(\beta)$ from below. In view
of \cref{difference,peak}, $M\leq\mathcal C n^{10/7}$ and the logarithm
of the cost in \cref{moving} is $o(n^2)$.

\begin{lemma}\label{logarithm}
For every $\beta\in(0,t_0)$ there exists $\mathcal C_\beta>0$ such that
\begin{align}
\label{logbound}
\log \rho_j(\beta)\geq-\mathcal C_\beta n^{40/21},\qquad 1\leq j\leq n .
\end{align}
\end{lemma}

\begin{proof}
The boundary terms arising from differentiation of \cref{pieces}
vanish. By \cref{difference}, $0\leq q\leq\mathcal C(1+V^2)$, where
$\mathcal C$ depends only on $\norm U_\infty$. Using \cref{interpolation}
on $(r_{j-1}(t),r_j(t))$, we obtain
\begin{align}
\label{lobe}
\rho_j'&=-2\int_{r_{j-1}(t)}^{r_j(t)} V_x^2\dd x
+2\int_{r_{j-1}(t)}^{r_j(t)}qV^2\dd x\notag\\
&\leq-\int_{r_{j-1}(t)}^{r_j(t)}V_x^2\dd x
+\mathcal C(\rho_j+\rho_j^3).
\end{align}
The same computation on $(0,2)$ gives
$\rho'\leq\mathcal C(\rho+\rho^3)$ for $\rho=\norm V_2^2$.
As long as $\rho\leq1$ we have $\rho'\leq2\mathcal C\rho$.
Since $\rho(t_0)=\delta^2$, it follows that
\begin{align}
\label{whole}
\rho(t)\geq e^{-2\mathcal Ct_0}\min(1,\delta^2),\qquad 0<t\leq t_0 .
\end{align}
Indeed, a smaller value could reach neither $1$ nor $\delta^2$ by
time $t_0$. Similarly, it suffices to consider
$\rho_j(\beta)<e^{-2\mathcal Ct_0}$, in which case \cref{lobe} gives
\begin{align*}
\rho_j(t)\leq e^{2\mathcal C(t-\beta)}\rho_j(\beta),
\qquad\beta\leq t\leq t_0 .
\end{align*}
Since $V$ has a constant sign on the nodal interval, integration of
the equation over this interval yields
\begin{align*}
\frac d{dt}\int_{r_{j-1}(t)}^{r_j(t)}|V|\dd x
=\int_{r_{j-1}(t)}^{r_j(t)}q|V|\dd x -|V_x(t,r_{j-1}(t))|-|V_x(t,r_j(t))| .
\end{align*}
Choose for $\gamma$ one of the endpoints of $(r_{j-1}(t),r_{j}(t))$ that lies in
$(0,2)$.
Using $\int_{r_{j-1}(t)}^{r_j(t)}|V|\dd x\leq\mathcal C\sqrt{\rho_j(\beta)}$ on $(\beta,t_0)$ and integrating
in time, we find
\begin{align*}
\int_\beta^{t_0}|V_x(t,\gamma(t))|\dd t\leq \mathcal C(1+M^2)\sqrt{\rho_j(\beta)}.
\end{align*}
Combining this inequality with \cref{moving,whole}, we obtain
\begin{align*}
0<c\leq\norm V_{L^2(I_0\times (0,2))}
\leq \mathcal C\exp\bigl(\mathcal C(1+M^{4/3})\bigr)(1+M^2)\sqrt{\rho_j(\beta)}.
\end{align*}
We conclude by \cref{peak}, since $(10/7)(4/3)=40/21<2$.
\end{proof}

\subsection{Number of intervals on which the difference is large}
We fix $0<\alpha<\beta<t_0$. On an interval of length at most $K/n$,
the Poincar\'e inequality gives a term of order $-n^2/K^2$ in the
logarithmic derivative of $\rho_j$. Summing over $j$, we can compare
the resulting decrease with the lower bound in \cref{logarithm}.
For $K\geq2$ put
$\eta=K^{-2}$ and denote by $N_K(t)$ the number of indices $j$ for
which at least one of the conditions
\begin{align}
\label{large}
r_j(t) - r_{j-1}(t)\leq K/n,\qquad \rho_j(t)>\eta n
\end{align}
fails. Every interval satisfying both conditions contains a point
at which $|V|\geq n\sqrt{\eta/K}$.
\begin{lemma}\label{count}
There exists a constant $\mathcal C$ independent of $K$ such that
\begin{align}
\label{fraction}
\limsup_{n\to\infty}\frac1n\int_\alpha^\beta N_K(t)\dd t
      \leq\frac{\mathcal C(\beta-\alpha)}{K}.
\end{align}
\end{lemma}

\begin{proof}
Let $N_0(t)$ be the number of indices with $\rho_j(t)\leq\eta n$ and
$r_j(t) - r_{j-1}(t)\leq K/n$. By \cref{lobe},
\begin{align*}
(\log \rho_j(t))'\leq-\frac{\pi^2}{(r_j(t) - r_{j-1}(t))^2}+\mathcal C(1+\rho_j(t)^2) .
\end{align*}
Summing over the indices with $\rho_j\leq\eta n$, we get an upper
bound $-\pi^2n^2N_0(t)/K^2+\mathcal C(n+\eta^2n^3)$. On the other intervals we
use the equality $\rho_j'=2\int_{r_{j-1}(t)}^{r_j(t)}VV_t\dd x$, which gives
\begin{align*}
\sum_{\rho_j>\eta n}|(\log \rho_j)'|
\leq\frac{2}{\sqrt{\eta n}}\sum_{j=1}^n\norm{V_t}_{L^2(r_{j-1}(t),r_{j}(t))}
\leq\frac{2}{\sqrt\eta}\norm{V_t}_2 .
\end{align*}
We now integrate the sum over all $j$. Since $V_t=Y_t-U_t$ and $U$ is fixed and smooth, \cref{action} gives
$\int_0^{t_0}\norm{V_t}_2^2\dd t\leq\mathcal C n^4$. Hence
\begin{align*}
\frac{\pi^2n^2}{K^2}\int_\alpha^\beta N_0(t)\dd t
&\leq \mathcal C(n+\eta^2n^3)(\beta-\alpha)+\mathcal C\eta^{-1/2}n^2 \\
&\quad+\sum_{j=1}^n\bigl(\log \rho_j(\alpha)-\log \rho_j(\beta)\bigr).
\end{align*}
Since $\norm V_2\leq\norm Y_2+\norm U_2$, by \cref{massbound,logbound} the last sum is bounded from above by
$n\log(\mathcal Cn^2)+\mathcal C_\beta n^{61/21}=o(n^3)$. Since the lengths of the
intervals add up to 2, at most $2n/K$ of them have length greater
than $K/n$. Thus $N_K\leq N_0+2n/K$. Dividing by $n^3$ and passing
to the limit for fixed $K$ gives \cref{fraction}, since
$K^2\eta^2=K^{-2}$.
\end{proof}

\section{A heat equation for the amplitude}\label{sec:amplitude}

\subsection{Amplitude and phase}
Let us return to the function $\bar y^0$ introduced in the first section.
By \cref{firstintegral}, $(\bar y^0,\bar y_x^0)$ runs along the closed curve
$(\bar y_x^0)^2+(\bar y^0)^4/2=1$ with nonvanishing velocity. By symmetry its period is
$2\ell$ and its first component vanishes precisely at the multiples
of $\ell$. Put
\begin{align*}
\Phi=\bigl(Y_x^2+\tfrac12Y^4\bigr)^{1/4},\qquad
\Psi=\bigl(V_x^2+\tfrac12V^4\bigr)^{1/4},
\end{align*}
so that $a_n=\Phi/n$ in \cref{normalized}. We first compare these
two functions. Since $\Phi$ is the $\ell^4$ norm of
$(|Y_x|^{1/2},2^{-1/4}Y)$ and $Y-V=U$, we have
\begin{align}
\label{amplitudecomparison}
|\Phi-\Psi|\leq |U_x|^{1/2}+2^{-1/4}|U|\leq\mathcal C .
\end{align}
In particular, $\Phi/n$ and $\Psi/n$ have the same weak limits.

Where $\Phi>0$ we can write locally
\begin{align}
\label{polar}
Y=\Phi\bar y^0(\vartheta),\qquad Y_x=\Phi^2\bar y^0_x(\vartheta).
\end{align}
Indeed, $(Y/\Phi,Y_x/\Phi^2)$ takes values on the above curve.
Only the values of $\bar y^0$ and $\bar y^0_x$ and derivatives of the
phase will occur in the formulas for $Y$. These are independent of
the choice of the local lifting.

The Jacobian determinant in \cref{polar} with respect to
$(\Phi,\vartheta)$ is $$-\Phi^2[(\bar y^0)^4+2(\bar y^0_x)^2]=-2\Phi^2.$$ Differentiating and using
$Y_{xx}=Y_t-Y^3$ gives, with $\bar y^0$ and $\bar y^0_x$ evaluated at $\vartheta$,
\begin{align}
\label{spatial}
\Phi_x&=\frac{\bar y^0_x Y_t}{2\Phi},&
\vartheta_x&=\Phi-\frac{\bar y^0Y_t}{2\Phi^2},\\
\label{temporal}
\Phi_t&=\frac{\bar y^0_x Y_{tx}+\Phi(\bar y^0)^3Y_t}{2\Phi},&
\vartheta_t&=\frac{\bar y^0_x Y_t}{\Phi}-\frac{\bar y^0 Y_{tx}}{2\Phi^2}.
\end{align}

We shall pass to the weak limit in $L^4((0,t_0)\times (0,2))$. To see that
$a_n$ is bounded in this space, observe that by \cref{massderivative},
\begin{align}
\label{fourth}
\int_0^2 \Phi^4\dd x=2\E(Y)+\int_0^2 Y^4\dd x =6\E(Y)+2\int_0^2 YY_t\dd x.
\end{align}
By \cref{massbound,action}, $\int_0^{t_0}\int_0^2|YY_t|\dd x\dd t\leq \mathcal Cn^3$.
It follows that $\int_0^{t_0}\int_0^2 \Phi^4\dd x\dd t\leq \mathcal Cn^4$.

\subsection{Integral of the amplitude}
We now use the zeros of $V$. Since all these zeros are simple,
$\Psi>0$ on $(0,t_0]\times[0,2]$. This set is simply connected.
Hence we can choose a smooth function $\theta$ such that
\begin{align*}
V=\Psi\bar y^0(\theta),\qquad V_x=\Psi^2\bar y^0_x(\theta).
\end{align*}
Put
\begin{align}
\label{remainder}
D=V_{xx}+V^3=V_t-3UV^2-3U^2V .
\end{align}
Since $U$ is fixed and smooth, \cref{action,fourth} give
\begin{align}
\label{remainderbound}
\int_0^{t_0}\int_0^2 D^2\dd x\dd t
\leq\mathcal C\int_0^{t_0}\int_0^2 (1+Y_t^2+Y^4)\dd x\dd t
\leq\mathcal C n^4 .
\end{align}
The same computation as for \cref{spatial} gives
\begin{align}
\label{spatialV}
\Psi_x=\frac{\bar y^0_x(\theta)D}{2\Psi},\qquad
\theta_x=\Psi-\frac{\bar y^0(\theta)D}{2\Psi^2}.
\end{align}
At a zero of $V$ we have $\theta_x=\Psi>0$. Thus on each closed
nodal interval, at any fixed positive time,
\begin{align}
\label{halfperiod}
0\leq\theta(x)-\theta(r_{j-1})\leq\ell,\qquad
\theta(r_j)-\theta(r_{j-1})=\ell .
\end{align}
In fact, after leaving one multiple of $\ell$ the phase cannot return
to that value with positive derivative without having already met a
multiple of $\ell$ in the interior. We do not require $\theta$ to
be monotone between two zeros.

One would like to integrate the second equality of \cref{spatialV}
and use the fact that $\theta(2)-\theta(0)=n\ell$. The term
$\bar y^0(\theta)D/(2\Psi^2)$ may, however, be large where $\Psi$
is small. To overcome this difficulty we use \cref{count}.
\begin{lemma}\label{amplitudemass}
For every $0<\alpha<\beta<t_0$,
\begin{align}
\label{masslimit}
\lim_{n\to\infty}\int_\alpha^\beta
\Bigl|\int_0^2 a_n(t,x)\dd x-\ell\Bigr|\dd t=0 .
\end{align}
\end{lemma}

\begin{proof}
Let $\chi$ be a smooth nondecreasing function on $[0,+\infty)$ equal
to 0 on $[0,1]$ and to 1 on $[2,+\infty)$. For $\rho>0$ set
$\chi_n=\chi(\Psi/(\rho n))$. It follows from \cref{spatialV} that
\begin{align}
\label{variation}
\int_0^2\bigl(|\partial_x\chi_n|+\chi_n|\theta_x-\Psi|\bigr)\dd x \leq\frac{C}{\rho^2n^2}\norm {D}_{L^1(0,2)}.
\end{align}
By
\cref{halfperiod}, $\theta(r_j)-\theta(r_{j-1})=\ell$, we
have
\begin{align*}
	\int_{r_{j-1}(t)}^{r_j(t)}\chi_n\theta_x\dd x
	&=\int_{r_{j-1}(t)}^{r_j(t)}\chi_n\,\partial_x\bigl(\theta-\theta(r_{j-1})\bigr)\dd x\\
	&=\Bigl[\chi_n\bigl(\theta-\theta(r_{j-1})\bigr)\Bigr]_{r_{j-1}}^{r_j}
	-\int_{r_{j-1}(t)}^{r_j(t)}(\theta-\theta(r_{j-1}))\partial_x\chi_n\dd x\\
	&=\ell\,\chi_n(r_j)
	-\int_{r_{j-1}(t)}^{r_j(t)}(\theta-\theta(r_{j-1}))\partial_x\chi_n\dd x .
\end{align*}
Subtracting $\ell \max\limits_{x\in [r_{j-1}(t),r_j(t)]}\chi_n(t,x)$ gives
\begin{align*}
&\int_{r_{j-1}(t)}^{r_j(t)}\chi_n\theta_x\dd x-\ell \max\limits_{x\in [r_{j-1}(t),r_j(t)]}\chi_n(t,x)
\\ &=\ell\bigl(\chi_n(r_j)-\max\limits_{x\in [r_{j-1}(t),r_j(t)]}\chi_n(t,x)\bigr)
-\int_{r_{j-1}(t)}^{r_j(t)}(\theta-\theta(r_{j-1}))\partial_x\chi_n\dd x .
\end{align*}
By \cref{halfperiod}, $0\leq\theta-\theta(r_{j-1})\leq\ell$
on $(r_{j-1}(t),r_j(t))$,
\[
\Big|\chi_n(r_j)-\max\limits_{x\in [r_{j-1}(t),r_j(t)]}\chi_n(t,x)\Big|\leq\int_{r_{j-1}(t)}^{r_j(t)}|\partial_x\chi_n|\dd x .
\]
Consequently the absolute value of the right-hand side is bounded by
$
2\ell\int_{r_{j-1}(t)}^{r_j(t)}|\partial_x\chi_n|\dd x.
$
Moreover, $(1-\chi_n)\Psi/n\leq2\rho$. Summation over $j$, followed by
division by $n$, gives by \cref{variation}
\begin{align}
\label{phasecount}
\Bigl|\int_0^2 \frac{\Psi}{n}\dd x-\frac{\ell}{n}\sum_{j=1}^n \max\limits_{x\in [r_{j-1}(t),r_j(t)]}\chi_n(t,x)\Bigr| \leq4\rho+\frac{\mathcal C}{\rho^2n^3}\norm{ D}_{L^1(0,2)}.
\end{align}
Take $\rho=\tfrac14\sqrt{\eta/K}$ with $\eta=K^{-2}$ as in
\cref{large}. Since $\Psi\geq2^{-1/4}|V|$, we have $\max\limits_{x\in [r_{j-1}(t),r_j(t)]}\chi_n(t,x)=1$ on every
interval satisfying \cref{large}. Hence
$$n-N_K(t)\leq\sum\limits_{j=1}^n \max\limits_{x\in [r_{j-1}(t),r_j(t)]}\chi_n(t,x)\leq n.$$ By \cref{remainderbound}
the integral in time of the last term in \cref{phasecount} is at most
$\mathcal C/(\rho^2n)$. For fixed $K$, using \cref{fraction} we obtain
\begin{align*}
\limsup_{n\to\infty}\int_\alpha^\beta
\Bigl|\int_0^2 \frac{\Psi}{n}\dd x-\ell\Bigr|\dd t
\leq(\beta-\alpha)(4\rho+\mathcal C/K).
\end{align*}
Letting $K$ tend to infinity and using $|a_n-\Psi/n|\leq\mathcal C/n$
by \cref{amplitudecomparison} proves \cref{masslimit}.
\end{proof}

\subsection{An identity for functions of the amplitude}
Having proved \cref{masslimit}, we return to $Y$.
To understand the coefficient 3 in \cref{limitproblem}, notice that
wherever $\Phi>0$, \cref{spatial,temporal} give
\begin{align*}
\vartheta_t=\partial_x(\vartheta_x+2\Phi)-\frac{3\bar y^0\bar y^0_x Y_t^2}{4\Phi^4}.
\end{align*}
If we could replace $\vartheta_x/n$ by $\Phi/n$ and neglect the last
term after division by $n$, differentiation in $x$ would give the
desired heat equation in the limit. Recall that $\Phi=\bigl(Y_x^2+\tfrac12Y^4\bigr)^{1/4}$. The negative powers of $\Phi$ prevent
us from doing this directly. We therefore derive a formula in which
we can cut off the small values of $\Phi$ while retaining the sign of the
term produced by the cut-off.
\begin{lemma}\label{identity}
Let $\Lambda\in C^\infty([0,+\infty))$ vanish in a neighborhood of
zero. With primes denoting
derivatives of $\Lambda$ at $\Phi$, set
\begin{align}
\label{corrected}
F=\Lambda(\Phi)-\frac{\Lambda' \bar y^0 Y_t}{2\Phi^2},\qquad
R=\frac{(\Phi\Lambda''-3\Lambda')\bar y^0 \bar y^0_x Y_t^2}{4\Phi^4}.
\end{align}
We set $F=R=0$ where $\Phi=0$. Then, with the same convention for
the quotient on the right-hand side,
\begin{align}
\label{balance}
F_t-\partial_{xx}\bigl(F+2\Lambda(\Phi)\bigr) =-\frac{\Lambda''}{2\Phi^2}Y_t^2+\partial_x R.
\end{align}
At $x=0$ and $x=2$ we have $R=\partial_x(F+2\Lambda(\Phi))=0$.
\end{lemma}

\begin{proof}
We first work where $\Phi>0$. By \cref{spatial,temporal} and
$2(\bar y^0_x)^2+(\bar y^0)^4=2$ we have
\begin{align*}
\Phi_t(\vartheta_x-\Phi)-\Phi_x\vartheta_t=-\frac{Y_t^2}{2\Phi^2}.
\end{align*}
Since $F=\Lambda(\Phi)+\Lambda'(\vartheta_x-\Phi)$, commutation of the
derivatives of $\vartheta$ yields
\begin{align}
\label{balancefirst}
F_t-\partial_x(\Lambda'\vartheta_t)
=\Lambda''\bigl(\Phi_t(\vartheta_x-\Phi)-\Phi_x\vartheta_t\bigr)
=-\frac{\Lambda'' Y_t^2}{2\Phi^2}.
\end{align}
It remains to compute the flux. Differentiating
$F+2\Lambda(\Phi)=3\Lambda(\Phi)-\Lambda'YY_t/(2\Phi^3)$ gives
\begin{align*}
\partial_x(F+2\Lambda(\Phi))
&=3\Lambda'\Phi_x-\frac{\Lambda'}{2\Phi^3}(Y_xY_t+YY_{tx})
    -\frac{\Phi\Lambda''-3\Lambda'}{2\Phi^4}\Phi_xYY_t\\
&=\Lambda'\biggl(\frac{\bar y^0_xY_t}{\Phi}-\frac{\bar y^0Y_{tx}}{2\Phi^2}\biggr)-R
=\Lambda'\vartheta_t-R .
\end{align*}
Together with \cref{balancefirst} this proves \cref{balance} where
$\Phi>0$. At either endpoint with $\Phi>0$, $\bar y^0=Y_t=0$ and
consequently $\vartheta_t=R=0$. All the terms in \cref{balance}
vanish in a neighborhood of each point where $\Phi=0$, which proves
both assertions also in that case.
\end{proof}

\subsection{Passage to the limit}
We finish the proof of \cref{slope}. By \cref{fourth}, after
extraction of a subsequence, $a_n$ converges weakly in
$L^4((0,t_0)\times (0,2))$ to a nonnegative function $a$. By
\cref{amplitudemass},
\begin{align}
\label{total}
\int_0^2 a(t,x)\dd x=\ell\qquad\text{for almost every }t\in(0,t_0).
\end{align}

\step{First}
With the function $\chi$ of the proof of \cref{amplitudemass}, put
$\Phi_\rho(s)=\int_0^s\chi(r/\rho)\dd r$ for $s\geq0$. Use
$\Lambda(\Phi)=\Phi_\rho(\Phi/n)$ in \cref{identity}. This function is
convex, its derivatives vanish for $\Phi\leq\rho n$, and
$|\Lambda'|+|\Phi\Lambda''|\leq \mathcal C/n$. We have
$|\Lambda(\Phi)-a_n|\leq2\rho$ and, by \cref{corrected},
\begin{align*}
|F-\Lambda(\Phi)|\leq\frac{\mathcal C_\rho}{n^3}|Y_t|,\qquad
|R|\leq\frac{\mathcal C_\rho}{n^5}Y_t^2 .
\end{align*}
Thus, for fixed $\rho$, the $L^1((0,t_0)\times (0,2))$ norms of
$F-\Lambda(\Phi)$ and $R$ are bounded by $\mathcal C_\rho/n$ by \cref{action}.

Let $\zeta\geq0$ be smooth on $(0,t_0)\times[0,2]$, compactly
supported in time, with $\zeta_x(t,0)=\zeta_x(t,2)=0$.
Integrating \cref{balance} by parts and using both boundary
equalities in \cref{identity}, we obtain
\begin{align*}
\int_0^{t_0}\int_0^2\bigl[-F\zeta_t-(F+2\Lambda(\Phi))\zeta_{xx}+R\zeta_x\bigr]\dd x\dd t
=-\int_0^{t_0}\int_0^2\frac{\Lambda''Y_t^2}{2\Phi^2}\zeta\dd x\dd t\leq 0,
\end{align*}
where the integrals are over $(0,t_0)\times (0,2)$. Replacing $F$ and
$\Lambda(\Phi)$ by $a_n$ and omitting $R$ introduces an error bounded
by $\mathcal C_\zeta\rho+\mathcal C_{\rho,\zeta}/n$. Letting first $n$ tend to infinity
and then $\rho$ tend to zero gives
\begin{align}
\label{subsolution}
\int_0^{t_0}\int_0^2 a(-\zeta_t-3\zeta_{xx})\dd x\dd t\leq0.
\end{align}

\step{Second}
Equality holds in \cref{subsolution} for functions of time alone,
by \cref{total}. For an arbitrary test function $\zeta$ satisfying
the same support and boundary conditions choose a smooth function
$\omega$ compactly supported in $(0,t_0)$ with $\omega(t)\geq|\zeta(t,x)|$
for all $x$. Applying \cref{subsolution} to $\omega+\zeta$ and
$\omega-\zeta$ shows that equality holds for $\zeta$. This proves
\cref{limitproblem} in the weak sense.

In particular, the Fourier coefficients
$\widehat a_k(t)=\int_0^2 a(t,x)\cos(k\pi x/2)\dd x$ satisfy
\begin{align*}
\widehat a_k'+3(k\pi/2)^2\widehat a_k=0,\qquad k=0,1,\ldots,
\end{align*}
in the sense of distributions. Choose $t_2\in(0,\alpha)$ which is
a Lebesgue point for all these coefficients, with $a(t_2)\in L^4(0,2)$
nonnegative and of integral $\ell$. By completeness of the cosine
system, for almost every $t>t_2$ the function $a(t)$ is the solution
at time $t$ of the Neumann problem \cref{limitproblem} starting from
$a(t_2)$. Its kernel is a sum of positive reflected Gaussians.
Consequently $a$ has a smooth representative on
$[\alpha,\beta]\times[0,2]$ and
\begin{align}
\label{strictpositive}
a(t,0)>0,\qquad \alpha\leq t\leq\beta .
\end{align}

\step{Third}
It remains to relate this boundary value to the derivatives of $Y_n$
at $0$. For fixed $t>0$, $\Phi^2$ is the Euclidean norm of
$(Y_x,Y^2/\sqrt2)$ and is therefore absolutely continuous in $x$.
Its derivative vanishes almost everywhere on its zero set. Elsewhere
\cref{spatial} gives $(\Phi^2)_x=\bar y^0_xY_t$. Since
$|\bar y^0_x|\leq1$, we get
\begin{align*}
|a_n(t,x)-a_n(t,0)|
\leq\frac1n\Bigl(\int_0^x |Y_t(t,z)|\dd z\Bigr)^{1/2}
\leq\frac{x^{1/4}}n\norm{Y_t(t)}_2^{1/2}.
\end{align*}
Integrating in time and using H\"older's inequality and \cref{action}
gives, for $0<h<2$,
\begin{align*}
\Bigl|\int_\alpha^\beta a_n(t,0)\dd t
-\frac1h\int_\alpha^\beta\int_0^h a_n(t,x)\dd x\dd t\Bigr|
\leq \mathcal Ch^{1/4}.
\end{align*}
For fixed $h$ we can pass to the limit in the double integral by
weak convergence. Letting $h$ tend to zero and using \cref{strictpositive},
we conclude that along this subsequence
\begin{align*}
\lim_{n\to\infty}\frac1n\int_\alpha^\beta|Y_{n,x}(t,0)|^{1/2}\dd t
=\int_\alpha^\beta a(t,0)\dd t>0.
\end{align*}
If \cref{slopebound} were false, we could have started with a
subsequence on which the left-hand side tended to zero. This
contradiction completes the proof of \cref{slope}.\hfill$\square$

\section{Local exact controllability to trajectories}\label{sec:tracking}

Let us prove \cref{tracking}. We first take $u=\widehat u$ in order
to make the difference of the two states small in $L^\infty(0,1)$.
We shall then use a distributed control on the added interval $(1,2)$
and take the value of the solution at $x=1$.

\subsection{The solution with the reference control}
Fix $\tau>0$ and $B>0$ as in \cref{tracking}. Put $s=\tau/2$ and
$\varepsilon=\norm{v_0-\widehat y(0)}_{L^2(0,1)}$. In this section
the constants $\mathcal C$ may depend on $\tau$ and $B$. For
$u=\widehat u$ the difference $v=y-\widehat y$ satisfies
\begin{align}
\label{freeerror}
\begin{cases}
v_t=v_{xx}+3\widehat y^2v+3\widehat yv^2+v^3,
  & 0<t<s,\quad 0<x<1,\\
v(t,0)=v(t,1)=0,\\
v(0,x)=v_0(x)-\widehat y(0,x).
\end{cases}
\end{align}
Since the initial condition is bounded, \cref{freeerror} has a
bounded mild solution for small time. We claim that, if $\varepsilon$
is small enough, this solution exists up to time $s$ and
\begin{align}
\label{localsmoothing}
v(s)\in H^1_0(0,1),\qquad
\norm{v(s)}_{L^\infty(0,1)}\leq\mathcal C\varepsilon .
\end{align}

Indeed, put $\rho(t)=\norm{v(t)}_{L^2(0,1)}^2$. Multiplying
\cref{freeerror} by $2v$ and using \cref{interpolation} on $(0,1)$
as in the proof of \cref{lobe}, we obtain
\begin{align*}
\rho'(t)+\norm{v_x(t)}_{L^2(0,1)}^2
\leq\mathcal C(\rho(t)+\rho(t)^3).
\end{align*}
This computation is justified by the energy identity for the linear
heat equation with the bounded right-hand side
$f_1=3\widehat y^2v+3\widehat yv^2+v^3$. As long as $\rho\leq1$,
we have $\rho'\leq2\mathcal C\rho$. Thus, for $\varepsilon$ small
enough and $t\leq s$ in the interval of existence,
\begin{align*}
\rho(t)+\int_0^t\norm{v_x(r)}_{L^2(0,1)}^2\dd r
\leq\mathcal C\varepsilon^2 .
\end{align*}
Now
\begin{align*}
\int_0^1 v^6\dd x\leq\norm v_{L^\infty(0,1)}^4\rho
\leq4\rho^2\norm{v_x}_{L^2(0,1)}^2 .
\end{align*}
Hence $\norm{f_1}_{L^2((0,t)\times(0,1))}\leq\mathcal C\varepsilon$.
By the sine expansion and the Cauchy--Schwarz inequality,
\begin{align}
\label{heatbound}
\norm{S_l(r)w}_{L^\infty(0,l)}
\leq\mathcal C r^{-1/4}\norm w_{L^2(0,l)},
\qquad l=1,2,\quad 0<r\leq s .
\end{align}
Using \cref{heatbound} and the Cauchy--Schwarz inequality in time,
we get
\begin{align*}
\norm{v(t)}_{L^\infty(0,1)}
&\leq\mathcal C t^{-1/4}\varepsilon
+\mathcal C\int_0^t(t-r)^{-1/4}\norm{f_1(r)}_{L^2(0,1)}\dd r\\
&\leq\mathcal C(t^{-1/4}+1)\varepsilon .
\end{align*}
This bound and local existence for bounded initial conditions exclude
blow-up up to time $s$. Since $f_1$ belongs to $L^2$, the same
sine series argument as in the proof of \cref{observation}, starting
at a time in $(0,s)$ at which $v$ belongs to $H^1_0(0,1)$, gives
$v(s)\in H^1_0(0,1)$. This proves \cref{localsmoothing}.

\subsection{A linear controllability property}
Put $Q=(0,s)\times(0,2)$, $\omega=(5/4,2)$ and
$Q_\omega=(0,s)\times\omega$. Let $q\in L^\infty(Q)$,
$\norm q_\infty\leq M$, where $M=3B^2+3B+1$. Let
$z_0\in L^2(0,2)$. We first show that one can find a control
$f\in L^2(Q_\omega)$ such that the solution of
\begin{align}
\label{internal}
\begin{cases}
z_t=z_{xx}+qz+\mathbf{1}_\omega f,& (t,x)\in Q,\\
z(t,0)=z(t,2)=0,\\
z(0,x)=z_0(x)
\end{cases}
\end{align}
satisfies
\begin{align}
\label{internalbound}
z(s)=0,\qquad \norm f_{L^2(Q_\omega)}
\leq\mathcal C\norm{z_0}_{L^2(0,2)} .
\end{align}
Here $\mathbf{1}_\omega f$ denotes the extension of $f$ by zero.

\step{First}
Let $w$ be a solution of \cref{linear} on $[0,s]$ with potential
$q$ and initial condition in $H^1_0(0,2)$. We shall prove that
\begin{align}
\label{internalobs}
\norm{w(s)}_{L^2(0,2)}^2\leq
\mathcal C\int_0^s\int_\omega w^2\dd x\dd t .
\end{align}
Let $\chi$ be a smooth function equal to $1$ on $[0,3/2]$ and to
$0$ on $[7/4,2]$. Extend $\chi w$ by zero up to $x=3$.
We apply \cref{carleman} on the time interval $(0,s)$ to $\chi w$,
denoting the large parameter in that inequality by $\lambda$.
The boundary term at $3$ vanishes. On $(0,2)$ we have
\begin{align*}
(\chi w)_t-(\chi w)_{xx}=q\chi w-2\chi' w_x-\chi''w .
\end{align*}
Taking $\lambda$ large enough, depending only on $s$ and $M$, we
absorb the term containing $q$ as in the third step of the proof of
\cref{observation}. Since $\phi\leq-\theta$ and
$\theta(t)=1/(t(s-t))$, we get
\begin{align}
\label{cutobs}
\int_{s/4}^{3s/4}\int_0^{3/2}w^2\dd x\dd t
\leq\mathcal C\int_0^s\int_{3/2}^{7/4}
e^{-2\lambda\theta}(w^2+w_x^2)\dd x\dd t .
\end{align}
Take $\eta\in C_c^\infty(\omega)$ equal to $1$ on $[3/2,7/4]$.
Multiplying the equation for $w$ by $e^{-2\lambda\theta}\eta^2w$,
integrating by parts and using $2|\eta\eta'ww_x|
\leq\eta^2w_x^2/2+2(\eta')^2w^2$, we find
\begin{align*}
\int_Q e^{-2\lambda\theta}\eta^2w_x^2\dd x\dd t
&\leq 2\int_Q e^{-2\lambda\theta}
\bigl((M+\lambda|\theta'|)\eta^2+2(\eta')^2\bigr)w^2\dd x\dd t\\
&\leq\mathcal C\int_{Q_\omega}w^2\dd x\dd t .
\end{align*}
Together with \cref{cutobs} this bounds the integral of $w^2$
on $(s/4,3s/4)\times(0,2)$. Since
$\norm{w(s)}_2\leq e^{M(s-t)}\norm{w(t)}_2$, we get
\cref{internalobs}. By density it holds for initial conditions in
$L^2(0,2)$.

\step{Second}
Let $p$ solve $-p_t=p_{xx}+qp$ with zero boundary values and
$p(s)=p_s\in L^2(0,2)$. Applying \cref{internalobs} to $p(s-t,x)$
with potential $q(s-t,x)$ gives
$\norm{p(0)}_2\leq\mathcal C\norm p_{L^2(Q_\omega)}$.
Hence the linear form
\begin{align*}
p|_{Q_\omega}\longmapsto-\langle z_0,p(0)\rangle_{L^2(0,2)}
\end{align*}
is well defined and has norm at most $\mathcal C\norm{z_0}_2$.
By the Hahn--Banach theorem and the Riesz representation theorem,
it is represented by a function $f$ satisfying the bound in
\cref{internalbound}. For this $f$, integrating \cref{internal}
against $p$ gives
\begin{align*}
\langle z(s),p_s\rangle_{L^2(0,2)}
=\langle z_0,p(0)\rangle_{L^2(0,2)}
+\int_{Q_\omega}fp\dd x\dd t=0 .
\end{align*}
This proves \cref{internalbound}.

\subsection{Choice of the potential}
We now take $z_0$ equal to $v(s)$ on $(0,1)$ and to zero on $(1,2)$.
By \cref{localsmoothing}, $z_0\in H^1_0(0,2)$ and
$\norm{z_0}_\infty\leq\mathcal C\varepsilon$. Let $a(t,x)$ be equal
to $\widehat y(s+t,x)$ on $(0,s)\times(0,1)$ and to zero on
$(0,s)\times(1,2)$. We use only the bound $|a|\leq B$ on the
larger interval. Put $j(r)=\max(-1,\min(1,r))$ and, for $w\in L^2(Q)$,
\begin{align*}
q_w=3a^2+3a j(w)+j(w)^2 .
\end{align*}
Then $|q_w|\leq M$. We want to obtain \cref{internalbound} for
\cref{internal} with $q=q_z$.

\step{First}
Fix $\mu>0$. For $q=q_w$ minimize
\begin{align*}
\norm f_{L^2(Q_\omega)}^2+\frac1\mu\norm{z(s)}_{L^2(0,2)}^2
\end{align*}
over $f\in L^2(Q_\omega)$, where $z$ is the solution of
\cref{internal}. Since $f\mapsto z(s)$ is continuous and affine,
the functional is coercive, strictly convex and weakly lower
semicontinuous. It has a unique minimizer. Comparing with a control
given by \cref{internalbound}, we get, for this minimizer and the
corresponding solution,
\begin{align}
\label{penalty}
\norm f_{L^2(Q_\omega)}+\mu^{-1/2}\norm{z(s)}_2
\leq\mathcal C\norm{z_0}_2 .
\end{align}
In particular the right-hand side is independent of $w$ and $\mu$.
By the energy inequality for \cref{internal},
\begin{align}
\label{compactstates}
\sup_{0\leq t\leq s}\norm{z(t)}_2+
\norm{z_x}_{L^2(Q)}+\norm{z_t}_{L^2(0,s;H^{-1}(0,2))}
\leq\mathcal C\norm{z_0}_2 .
\end{align}
The set of these solutions is relatively compact in $L^2(Q)$.
Indeed, by the bound on $z_x$ the tails of the sine expansions are
uniformly small in $L^2(Q)$, and by the bound on $z_t$ each
coefficient is bounded in $H^1(0,s)$.

\step{Second}
Let us check that, for fixed $\mu$, the map $w\mapsto z$ is continuous
in $L^2(Q)$. Let $w_i\to w$ in this space. Then $q_{w_i}\to q_w$
in $L^2(Q)$. By \cref{penalty,compactstates}, after extraction of a
subsequence the minimizing controls $f_i$ converge weakly to some
$f$ in $L^2(Q_\omega)$ and the corresponding solutions $z_i$ converge
strongly to some $z$ in $L^2(Q)$. Since
\begin{align*}
\norm{q_{w_i}z_i-q_wz}_{L^2(Q)}
\leq M\norm{z_i-z}_{L^2(Q)}
+\norm{(q_{w_i}-q_w)z}_{L^2(Q)},
\end{align*}
we have $q_{w_i}z_i\to q_wz$ in $L^2(Q)$, as is seen by approximating
$z$ by bounded functions in the last term. The heat integral formula
gives \cref{internal} for $z$ with $q=q_w$ and control $f$, as well
as weak convergence of $z_i(s)$ to $z(s)$ in $L^2(0,2)$.

For any fixed competing control the corresponding solutions converge
in $C([0,s];L^2(0,2))$. Indeed their difference from the solution
$\widetilde z$ for $q_w$ satisfies a linear equation with potential
$q_{w_i}$, zero initial condition and right-hand side
$(q_{w_i}-q_w)\widetilde z$ tending to zero in $L^2(Q)$. By weak
lower semicontinuity and comparison with every such control, $f$
is the minimizer for $w$. Uniqueness gives the convergence of the
whole sequence, which proves the continuity.

\step{Third}
By \cref{compactstates}, the map $w\mapsto z$ maps a closed ball of
$L^2(Q)$ centered at zero into itself. By Schauder's fixed point
theorem it has a fixed point. At this point $q=q_z$. Letting $\mu$
tend to zero, we can extract a subsequence as in the second step.
The same argument gives \cref{internal} with $q=q_z$ in the limit,
and \cref{penalty} gives \cref{internalbound}.

It remains to remove the truncation. By \cref{heatbound} and the
Cauchy--Schwarz inequality in time,
\begin{align*}
\norm z_{L^\infty(Q)}
&\leq\norm{z_0}_\infty+
\mathcal C\norm{q_z z+\mathbf{1}_\omega f}_{L^2(Q)}
\leq\mathcal C\varepsilon .
\end{align*}
Choosing $\varepsilon$ small enough, we get $j(z)=z$. Moreover
$z\in C([0,s];H^1_0(0,2))$ since $z_0\in H^1_0(0,2)$ and the
right-hand side belongs to $L^2(Q)$. On $(0,1)$ we have
\begin{align*}
z_t-z_{xx}=(\widehat y(s+t,x)+z)^3-\widehat y(s+t,x)^3 .
\end{align*}
Thus we take
\begin{align*}
u(t)=\widehat u(t)\quad(0<t<s),\qquad
u(s+t)=\widehat u(s+t)+z(t,1)\quad(0<t<s).
\end{align*}
The two solutions $\widehat y+v$ and $\widehat y(s+\cdot)+z$
agree at the junction by the choice of $z_0$. Since $z(s)=0$,
we have $y(\tau)=\widehat y(\tau)$. This proves
\cref{tracking} and completes the proof of \cref{main}.\hfill$\square$

\section*{Acknowledge} 

Professor Jean-Michel Coron suggested that we study this problem and generously shared his ideas on it. We would like to express out sincere gratitude to him.

\end{document}